\documentclass[11pt]{article}

\newif\ifsubmission
\ifdefined\SUBMISSION\submissiontrue\fi

\usepackage[margin=1in]{geometry}
\usepackage[T1]{fontenc}
\usepackage{lmodern}
\usepackage{amsmath,amssymb,amsfonts,amsthm,mathtools,mathrsfs}
\usepackage{graphicx}
\usepackage{tikz}
\usetikzlibrary{calc,positioning,fit,backgrounds}
\usepackage{booktabs}
\usepackage{enumitem}
\usepackage{xcolor}
\usepackage{indentfirst}
\ifsubmission
  \usepackage[nopatch=footnote]{microtype}
  \usepackage{setspace}
  \usepackage{lineno}
  \linenumbers
\else
  \usepackage{microtype}
\fi
\usepackage{aliascnt}
\usepackage{authblk}

\allowdisplaybreaks[2]
\numberwithin{equation}{section}

\newtheorem{theorem}{Theorem}[section]

\newaliascnt{lemma}{theorem}
\newtheorem{lemma}[lemma]{Lemma}
\aliascntresetthe{lemma}

\newaliascnt{proposition}{theorem}
\newtheorem{proposition}[proposition]{Proposition}
\aliascntresetthe{proposition}

\newaliascnt{corollary}{theorem}
\newtheorem{corollary}[corollary]{Corollary}
\aliascntresetthe{corollary}

\newaliascnt{claim}{theorem}

\aliascntresetthe{claim}

\newaliascnt{conjecture}{theorem}
\newtheorem{conjecture}[conjecture]{Conjecture}
\aliascntresetthe{conjecture}

\newaliascnt{question}{theorem}
\newtheorem{question}[question]{Question}
\aliascntresetthe{question}

\theoremstyle{definition}
\newaliascnt{definition}{theorem}
\newtheorem{definition}[definition]{Definition}
\aliascntresetthe{definition}

\newaliascnt{example}{theorem}
\newtheorem{example}[example]{Example}
\aliascntresetthe{example}

\theoremstyle{remark}
\newaliascnt{remark}{theorem}
\newtheorem{remark}[remark]{Remark}
\aliascntresetthe{remark}

\DeclareMathOperator{\ex}{ex}

\newcommand{\PP}{\mathbb{P}}
\newcommand{\EE}{\mathbb{E}}
\newcommand{\ind}{\mathbf{1}}
\newcommand{\eps}{\varepsilon}

\ifsubmission
  \usepackage[hidelinks]{hyperref}
\else
  \usepackage[colorlinks=true,linkcolor=blue!50!black,citecolor=blue!50!black,urlcolor=blue!50!black]{hyperref}
\fi
\usepackage{bookmark}
\usepackage[nameinlink,capitalise]{cleveref}

\crefname{theorem}{Theorem}{Theorems}
\Crefname{theorem}{Theorem}{Theorems}
\crefname{lemma}{Lemma}{Lemmas}
\Crefname{lemma}{Lemma}{Lemmas}
\crefname{proposition}{Proposition}{Propositions}
\Crefname{proposition}{Proposition}{Propositions}
\crefname{corollary}{Corollary}{Corollaries}
\Crefname{corollary}{Corollary}{Corollaries}
\crefname{claim}{Claim}{Claims}
\Crefname{claim}{Claim}{Claims}
\crefname{definition}{Definition}{Definitions}
\Crefname{definition}{Definition}{Definitions}
\crefname{conjecture}{Conjecture}{Conjectures}
\Crefname{conjecture}{Conjecture}{Conjectures}
\crefname{question}{Question}{Questions}
\Crefname{question}{Question}{Questions}
\crefname{example}{Example}{Examples}
\Crefname{example}{Example}{Examples}
\crefname{remark}{Remark}{Remarks}
\Crefname{remark}{Remark}{Remarks}
\crefname{section}{Section}{Sections}
\Crefname{section}{Section}{Sections}
\crefname{equation}{Equation}{Equations}
\Crefname{equation}{Equation}{Equations}

\newcommand{\keywords}[1]{\par\medskip\noindent\textbf{Keywords:} #1}
\newcommand{\msc}[1]{\par\smallskip\noindent\textbf{2020 Mathematics Subject Classification:} #1}

\begin{document}

\newif\ifauthorinfo
\authorinfotrue
\title{A leaf condition for the Bukh–Conlon conjecture\footnote{Corresponding author: Chang Liu (clnudt19@126.com)}}
\author[1,2]{Chang Liu}
\author[2]{Jue Dai}
\affil[1]{School of Mathematical Sciences and LPMC, Nankai University, \linebreak Tianjin 300071, China. }
\affil[2]{College of Science, National University of Defense Technology,\linebreak Changsha 410073, China}
\date{}
\ifauthorinfo
  \maketitle
\else
  \begin{center}
    {\LARGE A leaf condition for the Bukh–Conlon conjecture\par}
  \end{center}
  \medskip
\fi

\begin{abstract}
Let $(T,R)$ be a balanced rooted tree whose root set is precisely its set of leaves, put $I=V(T)\setminus R$ and $\rho=e(T)/|I|$, and let $T_R^k$ be the $k$-fold rooted blow-up of $T$. We prove that if every non-root vertex of $T$ has at least two root neighbours, then $\ex(n,T_R^k)=O_{T,k}\bigl(n^{2-1/\rho}\bigr)$ for every fixed $k\ge1$. This is the upper bound conjectured by Bukh and Conlon \cite{BC18} and, with their lower bound, gives $\ex(n,T_R^k)=\Theta_{T,k}\bigl(n^{2-1/\rho}\bigr)$ for all sufficiently large fixed $k$. The theorem recovers and extends the known bounds for complete bipartite graphs \cite{KST54}, the trees of Kang, Kim and Liu \cite{KKL21}, the height-two trees of Jiang, Jiang and Ma \cite{JJM22} and of Conlon and Janzer \cite{CJ22}, and the double stars of Jiang, Ma and Yepremyan \cite{JMY22}; it applies to the trees $T_{a,b}$ of Bukh and Conlon with $b\ge3a$ and realises every rational exponent in $[5/3,2)$ and every exponent $2-m/(3m-1)$. Finally, we reduce the Bukh–Conlon upper bound for balanced rooted trees to the case where the roots are precisely the leaves, using finitely many balanced trees of the same density. Hence, for each fixed $k$, the conjectured upper bound in the leaf-rooted case implies it in general.
\end{abstract}

\msc{05C35, 05C05, 05D40}

\section{Introduction}\label{sec:intro}

\subsection{Background: Turán exponents}\label{sec:background}

For a graph $F$, the \emph{Tur\'an number} $\ex(n,F)$ is the largest number of edges in an
$n$-vertex graph containing no copy of $F$ as a subgraph. The Erd\H{o}s--Stone--Simonovits
theorem \cite{ES66} states that
\[
 \ex(n,F)=\Bigl(1-\frac{1}{\chi(F)-1}+o(1)\Bigr)\binom n2
\]
for every graph $F$ with at least one edge. For bipartite $F$, this gives only $o(n^2)$.
The K\H{o}v\'ari--S\'os--Tur\'an theorem \cite{KST54} improves this to
$\ex(n,F)=O_F(n^{2-\varepsilon})$ for some $\varepsilon>0$, but the order of magnitude
is unknown even for $K_{4,4}$. We refer to \cite{FuSi13} for a survey.

Erd\H{o}s and Simonovits conjectured that every rational number $\alpha\in[1,2)$ is a
\emph{Tur\'an exponent}: there is a bipartite graph $F$ with
$\ex(n,F)=\Theta(n^\alpha)$. This is Problem~$\#571$ in Bloom's catalogue
\cite{Bloom571}. The conjecture was resolved in 2026. We first recall the earlier
finite-family result and the results for particular graphs.

Bukh and Conlon \cite[Theorem~1.1]{BC18} proved that for every rational $\alpha\in[1,2]$ there is a finite family $\mathcal F$ with $\ex(n,\mathcal F)=\Theta(n^\alpha)$, using the random algebraic method of Bukh \cite{Buk15}. Fitch \cite{Fitch19} proved the hypergraph analogue: for every integer $k\ge2$ and every rational $\alpha\in[1,k]$, there is a finite family $\mathcal F$ of $k$-uniform hypergraphs with $\ex_k(n,\mathcal F)=\Theta(n^\alpha)$. Here, for a $k$-uniform hypergraph $F$, $\ex_k(n,F)$ denotes the maximum number of edges in an $n$-vertex $k$-uniform hypergraph containing no copy of $F$; for a family $\mathcal F$, the notation means the maximum over hypergraphs
containing no member of $\mathcal F$. In the single-graph setting, examples include complete bipartite graphs, which realise $2-1/s$ when the larger part is sufficiently large \cite{BC18,KST54}; theta graphs and their subdivisions \cite{CJL21}; and rooted blow-ups of certain trees \cite{CJ22,JJM22,JLY26,JMY22,KKL21}. The last class is the subject of this paper.

In September 2026, a proof of Problem~$\#571$ was obtained using GPT-6 Astra and formalised in Lean during the FrontierMath Erd\H{o}s benchmark \cite{Erdos571Lean26,AdamczewskiBloom26}. In October, Conlon, Janzer, Jiang, Kim, Lee, Liu, Longbrake and Yepremyan gave a mathematical exposition \cite{Rational2026}.
Their recursive construction combines edge subdivisions with the addition of two roots, each adjacent to an original bipartition class. If $\alpha$ is the reciprocal rooted density, replacing each edge by a path of length $j+1$ in this construction transforms
$\alpha$ into $1-1/(\alpha+j+1)$, for $j\ge0$. Starting from $\alpha=1$, these transformations generate every rational number in $(0,1]$. The required upper bound adapts the method of Conlon, Janzer and Lee \cite{CJL21}.

In November 2026, Liu and Dai \cite{LD26} proved a single-hypergraph analogue: for every integer $k\ge2$ and every rational $r\in[0,1]$, there is a $k$-uniform hypergraph $F_{k,r}$ with $\ex_k(n,F_{k,r})=\Theta(n^{k-r})$. This strengthens Fitch's
finite-family result in this range. They also show that, for $k\ge4$, no single $k$-uniform hypergraph has this order of magnitude when $\lceil k/2\rceil<r\le k-1$.

These results construct a graph or hypergraph for each exponent, but do not determine the exponent of a prescribed rooted blow-up. This distinction, also noted by Jiang in the discussion of Problem~$\#571$ \cite{Jiang57126}, leads to the conjecture of Bukh and Conlon considered here.

\subsection{The conjecture of Bukh and Conlon}\label{sec:bc}

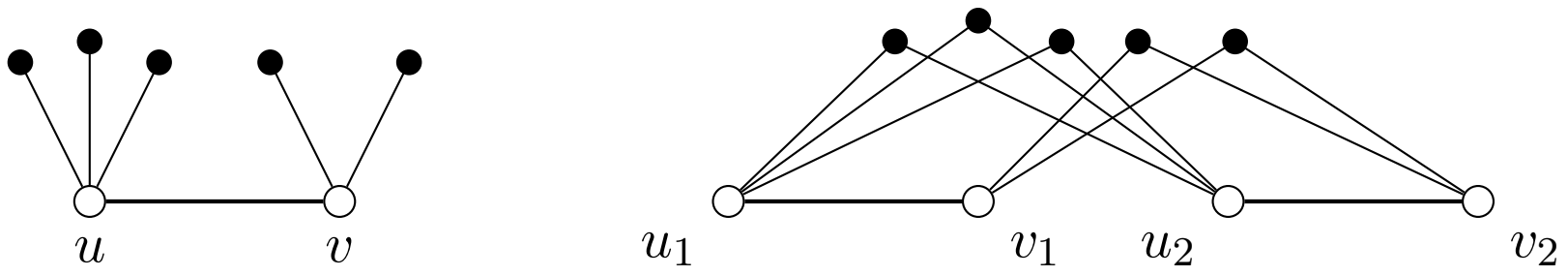
\begin{figure}[t]
\centering
\begin{tikzpicture}[scale=0.95,
  root/.style={circle,fill=black,draw=black,inner sep=0pt,minimum size=4.6pt},
  nr/.style={circle,fill=white,draw=black,inner sep=0pt,minimum size=6pt}]
  \node[nr,label=below:{$u$}] (u) at (0,0) {};
  \node[nr,label=below:{$v$}] (v) at (1.8,0) {};
  \draw[thick] (u)--(v);
  \foreach \x/\y in {-0.5/1.0, 0/1.15, 0.5/1.0} {
    \draw (u)--(\x,\y); \node[root] at (\x,\y) {};
  }
  \foreach \x/\y in {1.3/1.0, 2.3/1.0} {
    \draw (v)--(\x,\y); \node[root] at (\x,\y) {};
  }
  \begin{scope}[xshift=4.6cm]
    \node[nr,label=below left:{$u_1$}]  (u1) at (0,0) {};
    \node[nr,label=below right:{$v_1$}] (v1) at (1.8,0) {};
    \node[nr,label=below left:{$u_2$}]  (u2) at (3.6,0) {};
    \node[nr,label=below right:{$v_2$}] (v2) at (5.4,0) {};
    \draw[thick] (u1)--(v1);
    \draw[thick] (u2)--(v2);
    \foreach \x/\y in {1.2/1.15, 1.8/1.3, 2.4/1.15} {
      \draw (u1)--(\x,\y); \draw (u2)--(\x,\y);
    }
    \foreach \x/\y in {2.95/1.15, 3.65/1.15} {
      \draw (v1)--(\x,\y); \draw (v2)--(\x,\y);
    }
    \foreach \x/\y in {1.2/1.15, 1.8/1.3, 2.4/1.15, 2.95/1.15, 3.65/1.15} {
      \node[root] at (\x,\y) {};
    }
  \end{scope}
\end{tikzpicture}
\caption{A rooted tree $(T,R)$ with $d_R(u)=3$ and $d_R(v)=2$, and its $2$-fold rooted
blow-up $T_R^2$. Roots are drawn in black; the two copies of $T$ share the roots and have
disjoint non-root vertices.}
\label{fig:blowup}
\end{figure}

Following Bukh and Conlon \cite[Definition~1.1]{BC18}, a \emph{rooted tree} $(T,R)$ is a
tree $T$ together with a non-empty independent set $R\subsetneq V(T)$. The vertices in
$R$ are the \emph{roots}, and those in $I=V(T)\setminus R$ are the \emph{non-root
vertices}. For a positive integer $k$, the \emph{$k$-fold rooted blow-up} $T_R^k$ is
obtained from $k$ disjoint copies of $T$ by identifying corresponding roots and making
no other identifications; see \cref{fig:blowup}. Put
\[
 \rho=\rho(T,R)=\frac{e(T)}{|I|},\qquad e_S=e(T[R\cup S])\quad(S\subseteq I).
\]
The rooted tree is \emph{balanced} if
\[
 e(T)-e(T-X)\ge\rho|X|\qquad(\varnothing\ne X\subseteq I),
\]
as in \cite[Definition~1.4]{BC18}. Equivalently, $e_S\le\rho|S|$ for every
$S\subseteq I$; see \cref{lem:balance}.

\begin{theorem}[Bukh--Conlon {\cite[Lemma~1.2]{BC18}}]\label{thm:bc}
Let $(T,R)$ be a balanced rooted tree of density $\rho$. There is $k_0=k_0(T,R)$ such that $\ex(n,T_R^k)=\Omega_{T,k}\bigl(n^{2-1/\rho}\bigr)$ for every fixed $k\ge k_0$.
\end{theorem}

Bukh and Conlon \cite{BC18} prove this lower bound for the family of graphs obtained from
$k$ copies of $T$ by identifying the roots, possibly with further identifications
outside $R$. That family contains $T_R^k$,
so the lower bound applies to this single graph. They conjectured the corresponding
upper bound.

\begin{conjecture}[Bukh--Conlon {\cite[Conjecture~3.1]{BC18}}]\label{conj:bc}
For every balanced rooted tree $(T,R)$ of density $\rho$ and every fixed $k\ge1$, $\ex(n,T_R^k)=O_{T,k}\bigl(n^{2-1/\rho}\bigr)$.
\end{conjecture}

Together with \cref{thm:bc}, this conjecture would determine $\ex(n,T_R^k)$ up to a constant factor for every sufficiently large fixed $k$. Several cases are known. Kang, Kim and Liu \cite{KKL21} obtained the exponents $2-a/b$ with $b\equiv\pm1\pmod a$. One ingredient is their bound for trees obtained by attaching
the same number of root leaves to every vertex of a star, including its centre \cite[Lemma~3.2]{KKL21}. Jiang, Jiang and Ma \cite[Theorem~1.2]{JJM22} and Conlon and Janzer \cite[Theorem~3.1]{CJ22} treat further height-two trees. Their results give, respectively, exponents $2-a/b$ with $\lfloor b/a\rfloor^3\le a\le b/(\lfloor b/a\rfloor+1)+1$ and with
$b\ge(a-1)^2$. The generalised-cube bound of Jiang, Ma and Yepremyan \cite[Theorem~1.6]{JMY22} gives the exponent $2-2/(2s+1)$ for double stars, whose two non-root vertices each have $s\ge2$ root leaves; see \cref{sec:comparison}. Their Theorem~1.9 also gives the exponent $7/5$ from rooted blow-ups of
the $3$-comb. More recently, Jiang, Longbrake and Yepremyan \cite[Theorem~1.7]{JLY26} treated certain subdivided height-two trees, obtaining exponents near $3/2$.

For $v\in I$, write $d_R(v)=|N_T(v)\cap R|$ for its number of \emph{root neighbours}. The results above concern specific families of trees. We allow the tree induced by the non-root vertices to be arbitrary, under the assumption that every non-root vertex has at least two root neighbours. The precise relation to the earlier tree families is discussed in \cref{sec:comparison}.

The main difficulty is the upper bound. The Bukh--Conlon lower-bound argument already applies to every balanced rooted bipartite graph \cite[Lemma~2.3]{KKL21}. To obtain $T_R^k$, we need $k$ embeddings with common root images and pairwise disjoint non-root images; many embeddings alone do not ensure this. Adding roots adjacent to an entire bipartition class and subdividing edges are useful operations for constructing graphs with specified exponents \cite{Rational2026,KKL21}, but they change the forbidden graph. The recursive constructions therefore do not establish
\cref{conj:bc} for a prescribed rooted tree.

\subsection{Main results}\label{sec:main}

We consider trees whose root set is precisely their leaf set. Then $I$ is non-empty,
$T[I]$ is a tree and $\rho>1$. By \cref{lem:balance}, balancedness is equivalent to
$e_S\le\rho|S|$ for every $S\subseteq I$.

\begin{theorem}\label{thm:main}
Let $(T,R)$ be a balanced rooted tree whose root set is precisely the set of leaves of $T$. If $d_R(v)\ge2$ for every $v\in I$, then $\ex(n,T_R^k)=O_{T,k}\bigl(n^{2-1/\rho}\bigr)$ for every fixed positive integer $k$.
\end{theorem}

Since $|R|\ge2m$, where $m=|I|$, the density satisfies $\rho\ge3-1/m$. The implicit constants depend only on $T$ and $k$. Together with \cref{thm:bc}, the main theorem gives the matching order for all sufficiently large fixed $k$.

\begin{corollary}\label{cor:order}
Let $(T,R)$ be a balanced rooted tree whose root set is precisely the set of leaves of $T$,
with $d_R(v)\ge2$ for every $v\in I$. There is $k_0=k_0(T,R)$ such that $\ex(n,T_R^k)=\Theta_{T,k}\bigl(n^{2-1/\rho}\bigr)$ for every fixed $k\ge k_0$.
\end{corollary}

The forbidden graph is thus prescribed by the rooted tree and the copy number, rather
than chosen only to realise a given rational exponent.

A sufficient condition can be stated in terms of density and maximum degree.

\begin{corollary}\label{cor:density}
Let $(T,R)$ be a balanced rooted tree whose root set is precisely the set of leaves of $T$. If $\rho>\Delta(T[I])+1$, then $\ex(n,T_R^k)=\Theta_{T,k}\bigl(n^{2-1/\rho}\bigr)$ for every sufficiently large fixed positive integer $k$.
\end{corollary}

In particular, $\rho>3$ suffices when $T[I]$ is a path. The main theorem also yields the following Tur\'an exponents.

\begin{corollary}\label{cor:rational-exponents}
Let $\alpha$ be a rational number such that either $\alpha\in[5/3,2)$ or
$\alpha=2-m/(3m-1)$ for some integer $m\ge1$. Then there is a bipartite graph $H$ such that $ \ex(n,H)=\Theta_H(n^\alpha)$.
\end{corollary}

Thus, the main theorem gives the conclusion of Problem~$\#571$ for these exponents. The interval $[5/3,2)$ is obtained from the standard Bukh--Conlon trees $T_{a,b}$ with $b\ge3a$ (\cref{sec:bc-trees}). The sequence $2-m/(3m-1)$, which begins with $3/2,8/5,13/8$ and increases to $5/3$, follows from \cref{cor:uniform} by attaching two root leaves to every vertex of an arbitrary
$m$-vertex tree.

The applications in \cref{sec:applications} include trees obtained by attaching
$r\ge2$ root leaves to every vertex of an arbitrary $m$-vertex tree. Their density is
$r+1-1/m$, giving the exponent $2-m/(m(r+1)-1)$ (\cref{cor:uniform}).
For the height-two trees of \cref{cor:height-two}, balancedness holds throughout the
range $t-1\le s\le h+t$, and the exponent is $2-(h+1)/(h(s+1)+t)$. Attaching $q$
root leaves to each non-root vertex raises the density by $q$ and gives exponent
$2-(h+1)/(h(s+1)+t+q(h+1))$ (\cref{cor:added-roots}).

\Cref{sec:comparison} gives the parameter correspondences with earlier results.
\Cref{cor:uniform} includes the equal-root double stars and the trees of
\cite{KKL21}. In the range $s,t\ge2$, \cref{cor:height-two} removes the additional
parameter restrictions in \cite{CJ22,JJM22}. The main theorem also allows arbitrary
internal trees and non-constant root-neighbour counts.
The same upper bound holds for balanced rooted trees with arbitrary independent
root sets when every non-root vertex has at least two root neighbours
(\cref{rem:independent-roots}).

\subsection{Proof outline and organisation}\label{sec:outline}

We prove a stronger embedding statement for near-regular bipartite hosts. For $\lambda>1$, call a tree rooted at its leaves \emph{$\lambda$-admissible}, if $d_R(v)\ge2$ for every $v\in I$ and $e_C\le\lambda|C|$ for every non-empty connected $C\subseteq I$. A balanced tree in \cref{thm:main} is $\rho$-admissible.
\Cref{prop:embedding} asserts that, for each fixed $k$, every such tree has a class-preserving rooted blow-up $T_R^k$ in every near-regular bipartite host with $n\ge n_0$ and $np^\lambda\ge M_0$. Here $p=d/n$ and $d$ is the average degree. The main theorem follows by regularisation.

The embedding proposition is proved by induction on $m=|I|$. For a fixed tree, a second induction reduces a set $D\subseteq I$, initially $I$. Each component $J$ of $T[I\setminus D]$ has a conditional root distribution and a weight supported on local
embeddings. Given its roots and all boundary images, the weight has small single-vertex atoms; with positive probability, all component weights have conditional means bounded away from zero. These are the conditions of \cref{def:phase}.

The outer induction excludes a component of $T[I\setminus D]$ with only one boundary vertex (\cref{lem:one-boundary}). At a single boundary edge, the two root trials at the interface provide the likelihood cancellation used below. After Bayes' formula and the comparison of the old and new boundary likelihoods, the resulting cost is $O(p^{-2})$, matching the replacement of two ordinary root trials. Contracting the components of $D$ and its complement then gives a leaf component $C$ on the $D$ side. At its unique boundary edge, two root neighbours are sampled jointly with a new boundary record. A likelihood estimate bounds the probability of predicting the entire tuple $X_C$ from the final root images (\cref{lem:component-recovery}). Choose $D'$ of maximum cardinality such that $X_{D'}$ can be predicted from $W$ on an event of positive probability. Then $D'\subsetneq D$. Conditional expectations define the weights for the next step, while truncation preserves the required atom bounds and positive conditional means (\cref{lem:kernel-update}). When $D$ is empty, \cref{lem:packing} gives embeddings with common roots and pairwise disjoint non-root images.

\Cref{sec:prelim} gives the preliminary estimates and states the embedding proposition. \Cref{sec:conditional} develops the conditional distributions and their update, and \cref{sec:proof} completes both inductions. \Cref{sec:applications} presents the
applications and concludes with a comparison with known results. \Cref{sec:general-roots} then reduces the general independent-root problem to the leaf-rooted case, and \cref{sec:remarks} concludes with remarks on the number of copies and on fewer root neighbours.
\section{Preliminaries}\label{sec:prelim}

\subsection{Notation and rooted trees}\label{sec:balance}

All graphs are finite and simple. For a graph $H$, we write $V(H)$ and $E(H)$ for its vertex and edge sets, $v(H)=|V(H)|$ and $e(H)=|E(H)|$. For $v\in V(H)$, the neighbourhood is $N_H(v)$ and the degree is $d_H(v)$; $\delta(H)$ and $\Delta(H)$ are the minimum and maximum degrees. For $S\subseteq V(H)$, the induced subgraph is $H[S]$ and $H-S=H[V(H)\setminus S]$. For $S\subseteq V(H)$, we write
\begin{equation*}
	N_H(S)=\Bigl(\bigcup_{v\in S}N_H(v)\Bigr)\setminus S
\end{equation*}
for the set of neighbours of $S$ outside $S$. We write $F\subseteq H$ if $F$ is a
subgraph of $H$. An \emph{embedding} of a graph $F$ into a graph $H$ is an injective
homomorphism; thus $\ex(n,F)$ is the largest number of edges in an $n$-vertex graph that
admits no embedding of $F$.

Let $T$ be a tree. A subset of $V(T)$ is \emph{independent} if it spans no edge, and the \emph{leaf set} of $T$ is $V_1(T):=\{v\in V(T):d_T(v)=1\}$.

\begin{definition}\label{def:rooted}
A \emph{rooted tree} $(T,R)$ consists of a tree $T$ and a non-empty independent set $R\subsetneq V(T)$; the vertices of $R$ are the \emph{roots} and the vertices of $I=V(T)\setminus R$ are
the \emph{non-root vertices}. For a positive integer $k$ the \emph{$k$-fold rooted blow-up} $T_R^k$ is obtained from $k$ disjoint copies of $T$ by identifying the copies of each root
and making no other identifications. For $v\in I$, the number of \emph{root neighbours} of $v$ is $d_R(v)=|N_T(v)\cap R|$.

The \emph{density} of $(T,R)$ is
\begin{equation*}
	\rho=\rho(T,R)=\frac{e(T)}{|I|},
\end{equation*}
which equals $(e(T)-e(T[R]))/|I|$ because $R$ is independent; this is the normalisation of \cite[Definition~1.3]{BC18}. The rooted tree is \emph{balanced} if
\begin{equation}\label{eq:balance}
 e(T)-e(T-X)\ge\rho|X|\qquad\text{for every non-empty }X\subseteq I .
\end{equation}
\end{definition}

Throughout, $(T,R)$ is a rooted tree with $I\ne\varnothing$, and $m=|I|$.

By \cref{lem:balance} below, a rooted tree whose root set is its leaf set has $e(T)=m+|R|-1$
and is balanced if and only if $e(T[R\cup S])\le\rho|S|$ for every $S\subseteq I$. We write
\begin{equation*}
	e_S=e(T[R\cup S])\qquad(S\subseteq I)
\end{equation*}
for the number of edges of $T$ with both endpoints in $R\cup S$.

\begin{lemma}\label{lem:balance}
Let $(T,R)$ be a rooted tree, put $I=V(T)\setminus R$ and $m=|I|$, and write
$\rho=e(T)/m$. For every $S\subseteq I$,
\begin{equation}\label{eq:balance-complement}
 e(T)-e(T-S)=\rho m-e_{I\setminus S}.
\end{equation}
Consequently, $(T,R)$ is balanced if and only if $e_S\le\rho|S|$ for every
$S\subseteq I$. If $R$ is the leaf set, then $T[I]$ is a tree, every root has
exactly one neighbour, $e(T)=m+|R|-1$, and
\begin{equation}\label{eq:induced-count}
 e_S=e(T[S])+\sum_{v\in S}d_R(v).
\end{equation}
In particular, $e_S=|S|-1+\sum_{v\in S}d_R(v)$ for non-empty connected $S$.
In this case it suffices to check $e_S\le\rho|S|$ for connected $S$.
\end{lemma}

\begin{proof}
Since $T-S=T[R\cup(I\setminus S)]$, Eq.\eqref{eq:balance-complement} follows from $e(T)=\rho m$. The balance inequality for $S$ is therefore equivalent to $e_{I\setminus S}\le\rho|I\setminus S|$. Taking all complements proves the characterisation. If every root is a leaf, a path between two non-root vertices contains only non-root vertices. Thus $T[I]$ is connected and hence a tree. The remaining identities follow by counting edges. Finally, Eq.\eqref{eq:induced-count}
is additive over the components of $T[S]$.
\end{proof}

\subsection{Near-regular hosts and class correspondences}\label{sec:regular}

Let $G$ be a bipartite graph with classes $A$ and $B$. We say that $G$ is \emph{$\kappa$-near-regular} if
\begin{equation*}
	\Delta(G)\le\kappa\,\delta(G)\qquad\text{and}\qquad\delta(G)>0.
\end{equation*}
For such a graph, put
\begin{equation}\label{eq:scale}
 n=v(G),\qquad d=\frac{2e(G)}{n},\qquad p=\frac dn .
\end{equation}
Since $\Delta(G)\ge d\ge\delta(G)$, every vertex of $G$ has degree in $[d/\kappa,\kappa
d]$, and
\begin{equation}\label{eq:classes}
 \frac{n}{2\kappa}\le|A|,\,|B|\le n .
\end{equation}
Indeed $e(G)=nd/2\le|A|\Delta(G)\le|A|\kappa d$ and similarly for $B$. In particular
$p\le1$.

Let $A_T$ and $B_T$ be the two classes of the tree $T$. A \emph{class correspondence} is a
bijection $\{A_T,B_T\}\to\{A,B\}$. Every subgraph of $T$ inherits a bipartition from
$(A_T,B_T)$, and a homomorphism of such a subgraph into $G$ \emph{preserves the
correspondence} if it maps $A_T$ into the class paired with $A_T$. Since $T$ is a tree,
$T_R^k$ is bipartite, with classes induced by $(A_T,B_T)$. All embeddings of subgraphs of
$T$ into $G$ below preserve a fixed correspondence.

The following exact regularisation lemma is a consequence of the theorem of
Chakraborti, Janzer, Methuku and Montgomery \cite[Theorem~1.15]{CJMM26}.

\begin{lemma}[Exact regularisation {\cite[Theorem~1.15]{CJMM26}}]\label{lem:regularisation}
Let $0<\eta<1$ and $c_0>0$. There are constants $\beta=\beta(\eta)>0$ and
$N_0=N_0(\eta,c_0)$ such that, for every $N\ge N_0$, every graph $G_0$ on
$N$ vertices with $e(G_0)\ge c_0N^{1+\eta}$ contains a bipartite $d$-regular
subgraph $G$ with classes $A$ and $B$ such that, writing $n=v(G)$,
\begin{equation}\label{eq:regularised}
 n\ge N^{\beta},\qquad e(G)\ge\beta c_0n^{1+\eta}.
\end{equation}
\end{lemma}

\begin{proof}
Take a bipartite subgraph of $G_0$ with at least half its edges and apply
\cite[Theorem~1.15]{CJMM26}; after decreasing $\beta$ by an absolute factor,
the displayed bounds follow. A regular bipartite graph has equally sized
classes, since $d|A|=e(G)=d|B|$.
\end{proof}

Every subgraph of a $T_R^k$-free graph is $T_R^k$-free, so by \cref{lem:regularisation}
it suffices, for the upper bound of \cref{thm:main}, to consider regular bipartite
hosts. For $\lambda>1$, put $M=np^{\lambda}$.
Since $p=d/n$ and $\lambda>1$,
\begin{equation}\label{eq:recovery-scale}
 M=\Bigl(\frac{d}{n^{1-1/\lambda}}\Bigr)^{\lambda},
\end{equation}
so $M\to\infty$ if and only if $d/n^{1-1/\lambda}\to\infty$.

\subsection{Random tree homomorphisms}\label{sec:distribution}

Let $H$ be a tree with a prescribed bipartition $(A_H,B_H)$ and a fixed class
correspondence to $(A,B)$. Define
\begin{equation}\label{eq:nu}
 \nu_A(a)=\frac{d_G(a)}{e(G)}\ \ (a\in A),
 \qquad
 \nu_B(b)=\frac{d_G(b)}{e(G)}\ \ (b\in B).
\end{equation}
Each of $\nu_A,\nu_B$ is a probability distribution, and by \eqref{eq:classes} every atom
of either distribution lies in $[2/(\kappa n),2\kappa/n]$.

Choose a \emph{starting vertex} $v_0\in V(H)$ and let $X_{v_0}$ have the law $\nu$ on the
class of $G$ corresponding to the class of $v_0$. Expose $H$ from $v_0$: for each edge
$vw$ with $w$ a child of $v$ in this exposure, choose $X_w$ uniformly at random from
$N_G(X_v)$, independently of all previous choices. The resulting random map
$X=(X_v)_{v\in V(H)}$ is a \emph{random tree homomorphism}. This is the tree branching
random walk of Conlon, Kim, Lee and Lee~\cite[Section~2.1]{CKLL18}, conditioned on the
prescribed class correspondence.

For $S\subseteq I$, put $R_S=N_T(S)\cap R$ and $B_S=N_{T[I]}(S)$.
A \emph{root record} is a tuple $W=(W_r)_{r\in R}$, and for $J\subseteq I$, we write $W_J=(W_r)_{r\in R_J}$. All tuples are written in the order induced by a fixed ordering of $V(T)$, and the empty index set corresponds to the empty tuple. A map $\varphi$ defined on a set of vertices is written $\varphi_S$ for its restriction to $S$.

\begin{lemma}[Distribution of a random tree homomorphism]\label{lem:tree-distribution}
Let $H$ be a tree with a prescribed bipartition and a fixed class correspondence, and let
$X$ be the random tree homomorphism obtained from a starting vertex $v_0$.
\begin{enumerate}[label=\textup{(\roman*)},itemsep=2pt,topsep=2pt]
\item For every class-preserving homomorphism $\varphi:H\to G$,
 \begin{equation}\label{eq:tree-atom}
  \PP\bigl(X_v=\varphi(v)\ \text{for all }v\in V(H)\bigr)
  =\frac{1}{e(G)}\prod_{v\in V(H)}d_G(\varphi(v))^{1-d_H(v)},
 \end{equation}
 and this probability is zero for every other map $V(H)\to V(G)$.
\item The law of $X$ does not depend on the choice of $v_0$.
\item If $H'\subseteq H$ is connected, then $X|_{V(H')}$ has the law of the random tree
 homomorphism of $H'$ with the inherited bipartition and correspondence.
\item For $v\in V(H)$ the restrictions of $X$ to the components of $H-v$ are
 conditionally independent given $X_v$, and $X_w$ is uniform on $N_G(X_v)$ for every
 neighbour $w$ of $v$. In particular, for every edge $vw$ the pair $(X_v,X_w)$ is a
 uniformly random edge of $G$ with tail in the class of $v$.
\item If $H'$ is a connected subgraph of $H$ with $\ell$ vertices, then for every
 $\psi:V(H')\to V(G)$,
 \begin{equation}\label{eq:subtree-atom}
  \PP\bigl(X_v=\psi(v)\ \text{for all }v\in V(H')\bigr)\le\frac{2\kappa^{\ell}}{nd^{\ell-1}}.
 \end{equation}
\item For every finite set $F\subseteq V(G)$,
 \begin{equation}\label{eq:injective}
  \PP\bigl(X_u\ne X_v\ (u\ne v),\ X_v\notin F\ (v\in V(H))\bigr)
  \ge1-\frac{C_{H,\kappa}(|F|+1)}{d},
 \end{equation}
 where $C_{H,\kappa}$ depends only on $H$ and $\kappa$.
\end{enumerate}
\end{lemma}

\begin{proof}
Parts (i)--(iii) follow from the tree branching random walk formula and subtree
marginal property in~\cite[Section~2.1, equation~(2) and Proposition~2.2]{CKLL18}.
In a bipartite host, the event that the starting vertex lands in its prescribed class
has probability $1/2$ and forces the class correspondence throughout the tree.
Conditioning on this event changes the prefactor $1/(2e(G))$ in that formula to
$1/e(G)$, giving \eqref{eq:tree-atom}; the independence of the starting vertex and the
subtree marginal property are preserved under this conditioning.

(iv) Expose $H$ from $v_0=v$. The branches at $v$ are exposed independently, each
starting from the uniform choice of the image of its first vertex in $N_G(X_v)$.

(v) For $\ell=1$, the stationary distribution gives a bound $2\kappa/n$.
For $\ell\ge2$, all exponents $1-d_{H'}(v)$ in \eqref{eq:tree-atom} are
non-positive and their sum is $2-\ell$. Since $d_G(a)\ge d/\kappa$,
\[
 \PP(X_{H'}=\psi)\le\frac{2}{nd}(d/\kappa)^{2-\ell}
 \le\frac{2\kappa^\ell}{nd^{\ell-1}}.
\]

(vi) Expose $H$ from $v_0$. The image of $v_0$ lies in $F$ with probability at most
$2|F|\kappa/n\le2|F|\kappa/d$. Let $w\ne v_0$ be exposed when its parent $v$ has already
been exposed, and let $U$ be the set of vertices already chosen as images, together with
$F$. Conditionally on the past, $X_w$ is uniform on $N_G(X_v)$, so it lies in $U$ with
probability at most $|U|/d_G(X_v)\le|U|\kappa/d$. At that moment $|U|\le v(H)+|F|$.
Summing over the at most $v(H)$ vertices other than $v_0$ gives the claim with
$C_{H,\kappa}=2\kappa v(H)^2$.
\end{proof}

We apply \cref{lem:tree-distribution} to $H=T[I]$, which is a tree by
\cref{lem:balance} and inherits a bipartition from $T$. The root images are not part of
$X_{I}$; they are generated later by the root kernels of \cref{sec:kernels}.

\begin{lemma}[Initial prediction bound]\label{lem:initial-recovery}
Suppose $R$ is the leaf set, $e(T)\le\lambda m$, $M=np^\lambda$, and each
root is generated independently and uniformly from its parent's neighbourhood,
conditionally on $X_I$. Let $g:V(G)^R\to V(G)^I$ be any function. Then
\begin{equation}\label{eq:initial-recovery}
 \PP\bigl(X_I=g(W)\bigr)\le\frac{C_0}{n^{m}p^{e(T)}}\le C_0M^{-m},
\end{equation}
where $C_0=C_0(T,\kappa)$.
\end{lemma}

\begin{proof}
Every value of $W$ is a tuple of length $|R|$, so $W$ takes at most $n^{|R|}$ values.
For a fixed value $w$, the map $g(w)$ is a single element of $V(G)^{I}$, and the joint
record $(W,X_I)$ is the image under the random tree homomorphism of $T$ of the pair
$(g(w),w)$. By \cref{lem:tree-distribution}(i) applied to $H=T$, the probability of any
single value of this record is at most
\[
 \frac{1}{e(G)}\prod_{v\in V(T)}d_G(\varphi(v))^{1-d_T(v)}
 \le\frac{2\kappa^{v(T)}}{nd^{e(T)}},
\]
since the non-zero exponents are non-positive and the minimum degree is at least
$d/\kappa$. Their sum is $1-e(T)$, because $v(T)=e(T)+1$. Summing over the at most $n^{|R|}$ values of $w$ and using
$e(T)=m+|R|-1$ gives
\[
 \PP\bigl(X_I=g(W)\bigr)\le\frac{2\kappa^{v(T)}n^{|R|}}{nd^{e(T)}}
 =\frac{2\kappa^{v(T)}}{n^{m}p^{e(T)}} .
\]
This is the first inequality of \eqref{eq:initial-recovery}. For the second, $e(T)\le
\lambda m$ and $p\le1$ give $n^{m}p^{e(T)}\ge n^{m}p^{\lambda m}=M^{m}$.
\end{proof}

\subsection{Disjoint families from conditional atom bounds}\label{sec:packing}

Let $J\subseteq I$ be non-empty and connected. Keep the notation $R_J=N_T(J)\cap R$, and $B_J=N_{T[I]}(J)$.
Thus, $R_J$ is the set of roots adjacent to $J$ and $B_J$ is the set of non-root vertices outside $J$ adjacent to $J$. Throughout, $w_J\in V(G)^{R_J}$ and $x_{B_J}\in V(G)^{B_J}$ are fixed tuples.

\begin{lemma}[Packing]\label{lem:packing}
Let $J\subseteq I$ be non-empty and connected, let $w_J$ and $x_{B_J}$ satisfy
$\PP(W_J=w_J,\,X_{B_J}=x_{B_J})>0$, and let $h_J\in[0,1]$ be a function of
$(X_J,w_J,x_{B_J})$ such that $h_J>0$ only if the assignment
\[
 v\mapsto X_v\ (v\in J),\qquad r\mapsto w_r\ (r\in R_J),\qquad v\mapsto x_v\ (v\in B_J)
\]
is an embedding of $T[J\cup R_J\cup B_J]$ preserving the classes. Suppose that
\begin{equation}\label{eq:conditional-subatom}
 \max_{v\in J}\ \max_{a\in V(G)}
 \EE\bigl[h_J\ind_{\{X_v=a\}}\bigm|W_J=w_J,\,X_{B_J}=x_{B_J}\bigr]\le\delta_n
\end{equation}
and
\begin{equation}\label{eq:acceptance-mass}
 \EE\bigl[h_J\bigm|W_J=w_J,\,X_{B_J}=x_{B_J}\bigr]\ge\tau,
\end{equation}
where $\tau>0$ and $\delta_n\ge0$. Then $\delta_n>0$. Moreover, for every $F\subseteq
V(G)$ disjoint from $\{w_r:r\in R_J\}\cup\{x_v:v\in B_J\}$ there is a family $\mathcal F$
of embeddings of $T[J\cup R_J\cup B_J]$ into $G$ such that every $\varphi\in\mathcal F$
satisfies $\varphi(r)=w_r$ for $r\in R_J$ and $\varphi(v)=x_v$ for $v\in B_J$, the sets
$\varphi(J)$ with $\varphi\in\mathcal F$ are pairwise disjoint and disjoint from $F$, and
\begin{equation}\label{eq:packing-size}
 |\mathcal F|\ge\frac{\tau}{|J|^2\delta_n}-|F| .
\end{equation}
\end{lemma}

\begin{proof}

For the fixed conditioning tuple, define the finite measure
\[
 \mu(B)=\EE[h_J\ind_{\{X_J\in B\}}\mid W_J=w_J,X_{B_J}=x_{B_J}].
\]
Its total mass is at least $\tau$. If $\delta_n=0$, summing the weighted atoms of $X_v$ for any fixed $v\in J$ over $V(G)$ contradicts this positive mass. Thus $\delta_n>0$. Deleting assignments whose internal images meet $F$ removes at most $|J||F|\delta_n$ mass. Choose a maximal family $\mathcal F$ in the remaining support with pairwise disjoint internal images. By maximality every remaining assignment meets their union. This union has $|J||\mathcal F|$ vertices, so $\tau-|J||F|\delta_n\le |J|^2|\mathcal F|\delta_n$. This implies \eqref{eq:packing-size}. The support assumption gives all the required embedding properties.
\end{proof}

\subsection{The embedding proposition}\label{sec:embedding-proposition}

\begin{definition}\label{def:admissible-tree}
For a fixed $\lambda>1$, a tree $(T,R)$ rooted at its leaves is
\emph{$\lambda$-admissible} if $d_R(v)\ge2$ for every $v\in I$ and
$e_C\le\lambda|C|$ for every non-empty connected $C\subseteq I$.
\end{definition}

\begin{proposition}\label{prop:embedding}
Let $\lambda>1$ and let $(T,R)$ be $\lambda$-admissible. For every fixed
$k\ge1$, $\kappa\ge1$ and class correspondence there are $n_0,M_0$ such that
every $\kappa$-near-regular bipartite host with $n\ge n_0$ and
$np^\lambda\ge M_0$ contains a class-preserving copy of $T_R^k$.
\end{proposition}

We prove the proposition by induction on $m=|I|$, with $\lambda$ fixed.
The induction hypothesis applies to every admissible tree with fewer than $m$
non-root vertices, for every fixed copy number and near-regularity constant.
If the proposition fails for the current $m$, fix $T,k,\kappa$ and the
correspondence, and choose a counterexample sequence with $n\to\infty$ and
$M=np^\lambda\to\infty$. All phases below are defined along this sequence or along
a subsequence. Since $M\le n$ and $d\ge M^{1/\lambda}$, also $d\to\infty$.

\section{Conditional distributions of root images}\label{sec:conditional}

Throughout this section and Section~\ref{sec:proof}, we work in the counterexample sequence chosen in the proof of \cref{prop:embedding}. We keep $\lambda>1$, the $\lambda$-admissible tree $(T,R)$, the copy number $k$, the near-regularity constant $\kappa$, and the class correspondence fixed. All appeals to the induction hypothesis are for $\lambda$-admissible trees with fewer than $m$ non-root vertices. In particular, $d_R(v)\ge2$ for every $v\in I$ and
\begin{equation}\label{eq:lambda}
 e_C=|C|-1+\sum_{v\in C}d_R(v)\le\lambda|C|
 \qquad(\varnothing\ne C\subseteq I,\ T[C]\text{ connected}).
\end{equation}
Let $G$ be a $\kappa$-near-regular bipartite graph with a fixed class
correspondence, and let $X_I$ be a random tree homomorphism of $T[I]$.
We work along this counterexample sequence; thus $n\to\infty$ and $M=np^\lambda\to\infty$, so
$d\to\infty$. Constants may depend on the fixed tree and on the current phase, but
not on $n$; at each step we may pass to a subsequence.

The section first defines a phase, then excludes an old component with one boundary vertex, and finally prepares the two-root resampling and kernel update used in Section~\ref{sec:proof}.

\subsection{Root kernels and conditional weights}\label{sec:kernels}

For $S\subseteq I$, put $ R_S=N_T(S)\cap R$,  $B_S=N_{T[I]}(S)$, and $W_S=(W_r)_{r\in R_S}$. Each root has exactly one neighbour, so disjoint sets of non-root vertices have disjoint sets $R_S$. Let $D\subseteq I$. For each component $J$ of $T[I\setminus D]$,
a root kernel $K_J(w_J\mid x_J)$ is a probability distribution on root records for each $x_J$. Given $X_I$, generate the blocks $W_J$ independently with these kernels; generate each root at $D$ independently and uniformly from its parent's neighbourhood. In particular,
\begin{equation}\label{eq:kernel-product}
 \PP(W_{I\setminus D}=w\mid X_I=x_I)=\prod_J K_J(w_J\mid x_J).
\end{equation}
Coordinates within a block $W_J$ need not be independent.

\begin{definition}[Phase]\label{def:phase}
A phase consists of $D$, the kernels $K_J$, and functions
$h_J(x_J,w_J,x_{B_J})\in[0,1]$ such that:
\begin{enumerate}[label=\textup{(\roman*)},itemsep=2pt]
\item $h_J>0$ only on class-preserving embeddings of $T[J\cup R_J\cup B_J]$;
\item for every $(w_J,x_{B_J})$ of positive probability,
\begin{equation}\label{eq:conditional-subatom-phase}
 \max_{v\in J,\,a\in V(G)}
 \EE[h_J\ind_{\{X_v=a\}}\mid W_J=w_J,X_{B_J}=x_{B_J}]\le\delta_n,
\end{equation}
where $\delta_n\to0$;
\item for fixed $\tau,c_0>0$, the event
\begin{equation}\label{eq:phase-event}
 \mathcal E=\{(X_D,W_{I\setminus D})\text{ has distinct coordinates},\quad
 \EE[h_J\mid W_J,X_{B_J}]\ge\tau\text{ for every }J\}
\end{equation}
has probability at least $c_0$.
\end{enumerate}
\end{definition}

We condition only on tuples of positive probability; conditional distributions on all other tuples may be defined arbitrarily. Conditional weights used in a phase are set to zero on zero-probability local tuples. For $D=I$, there are no old components, so the ordinary root generation gives an initial phase with $\delta_n=1/n$, $\tau=1$ and $c_0=1/2$ for large $n$, by \cref{lem:tree-distribution}(vi).

Conditionally on
\begin{equation}\label{eq:phase-conditioning}
 L=(X_D,W_{I\setminus D}),
\end{equation}
the tuples $X_J$ are independent. The conditional law of each is its law given $(W_J,X_{B_J})$. Indeed, the tree homomorphism density factors over the components after the values on $D$ are fixed, and multiplying by \eqref{eq:kernel-product} preserves this factorisation. This observation will also be used after adjoining the auxiliary variables introduced below, whose laws depend only on $L$.

\subsection{Excluding an old component with one boundary vertex}

\begin{lemma}\label{lem:one-boundary}
Assume that, at the fixed $\lambda$, \cref{prop:embedding} holds for every $\lambda$-admissible tree with fewer than $m$ non-root vertices. In a counterexample sequence for a tree with $m$ non-root vertices, a phase with $D\ne\varnothing$ has $|B_U|\ge2$ for every component $U$ of $T[I\setminus D]$.
\end{lemma}
\begin{proof}
If $D=I$, there is nothing to prove, so assume $D\ne I$.
Since $U$ is a nonempty proper subset of $I$ and $T[I]$ is connected, $B_U\ne\varnothing$. Suppose $B_U=\{y\}$, and let $u\in U$ be adjacent to $y$. Put $I_0=I\setminus U$, $R_0=R_{I_0}$, and $S_0=T[I_0\cup R_0]$.
There is only one edge from $U$ to its complement, so $T[I_0]$ is connected. The smaller rooted tree $S_0$ retains every root at each vertex of $I_0$. Its root set is its leaf set,
$d_{R_0}(v)=d_R(v)\ge2$, and its induced edge count for every connected subset of $I_0$ is unchanged. Hence $S_0$ is $\lambda$-admissible and the induction hypothesis applies to its $K$-fold rooted blow-up for every fixed $K$. Choose one root $r$ at $y$ as a reference root. Since $r$ and $u$ are both neighbours of $y$, they belong to the same bipartition class.

We proceed in two stages. First, using the induction hypothesis for $S_0$, we show that all but $o(nd)$ oriented host edges can be registered in $K$-fold groups of the required type. Second, on the accepted configurations of the phase, we select eligible embeddings from one registered group and use \cref{lem:packing} to attach disjoint $U$-embeddings, thereby producing $T_R^k$. Here $k$ is the fixed copy number in the counterexample, whereas $K$ is an auxiliary integer to be chosen large below; the induction hypothesis for $S_0$ applies to every fixed $K$.

\emph{Registering rooted blow-ups of the smaller tree.}
Fix small $\eps>0$ and a large integer $K$, to be chosen below. For each possible reference-root image $x$, register groups of $K$ embeddings of $S_0$ with common root images, reference root at $x$, and pairwise disjoint non-root images. Each group uses $K$ previously unregistered oriented host edges $xb$, one for each image $b$ of $y$. An oriented edge is registered at most once.
For every $x,z$, impose the following additional bound: among the registered edges with tail $x$, at most $\eps d$ belong to groups in which some non-reference root has image $z$. Counts are per edge, so a group contributes $K$. Choose a maximal collection of groups subject to these conditions.

Let $F(x)$ be the set of vertices whose current count is greater than $\eps d-K$. Each registered edge contributes to at most $|R_0|-1$ counts, and $d_G(x)\le\kappa d$. Thus for large $n$,
\begin{equation}\label{eq:root-load}
 |F(x)|\le 2(|R_0|-1)\kappa/\eps.
\end{equation}
We claim that only $o(nd)$ oriented edges remain unregistered. Otherwise, a subsequence has at least $\gamma nd$ such edges for a fixed $\gamma>0$. On the host vertices form an undirected conflict graph with edges $xz$ for $z\in F(x)$, omitting loops. It has $O(n)$ edges by \eqref{eq:root-load}. Deleting vertices of conflict degree greater than a sufficiently large fixed $L_0$ removes at most $O(nd/L_0)$ host edges. Deleting the conflict edges themselves removes $O(n)=o(nd)$ further edges. A positive proportion of unregistered host edges remains, and the conflict graph now has maximum degree at most $L_0$.

Mark the remaining vertices independently with probability $1/2$, and keep a vertex when it is marked and all its conflict neighbours are unmarked. The kept set contains no conflict edge. Each remaining host edge has non-conflicting endpoints and survives with probability at least $2^{-2L_0-2}$. Some outcome therefore retains $\Omega(nd)$ unregistered host edges. If this subgraph contained a copy of $(S_0)_{R_0}^K$ with the fixed
correspondence, that copy would give an additional group: its non-reference roots avoid $F(x)$ and all its reference edges are unregistered. This would contradict maximality. Thus the subgraph contains no such copy.

To apply induction, successively delete vertices of degree less than $cd$ from this subgraph, where $c>0$ is a sufficiently small fixed constant. At most $cnd$ edges are lost. Call the remaining graph $G'$. It has $\Omega(nd)$ edges, minimum degree at least $cd$ and maximum degree at most $\kappa d$. Its order $n'$ satisfies $n'\ge2e(G')/(\kappa d)=\Omega(n)$, while $n'\le n$. Its average degree $d'$ is therefore $\Theta(d)$, so $n'(d'/n')^\lambda=\Theta(M)\to\infty$. The graph $G'$ is $(\kappa/c)$-near-regular, with $\kappa/c$ fixed on this subsequence. The induction hypothesis for $S_0$ with copy number $K$ therefore gives a contradiction. This proves the claim on unregistered edges.

\emph{Using the registered embeddings.}
Let $\mathcal B$ be the set of tuples $(f,b)=(W_U,X_y)$ with distinct
root and boundary images and
$\EE[h_U\mid W_U=f,X_y=b]\ge\tau$.
The phase event implies $\PP((W_U,X_y)\in\mathcal B)\ge c_0$.
Accept the actual $U$-assignment with probability $h_U$. Its accepted mass
on these tuples is
\begin{equation}\label{eq:branch-mass}
 \alpha_n=\EE[h_U\ind_{\{(W_U,X_y)\in\mathcal B\}}]\ge\tau c_0.
\end{equation}
Every tuple in $\mathcal B$ has, by \cref{lem:packing}, a family of
$\Omega(1/\delta_n)$ pairwise internally disjoint embeddings of
$T[U\cup R_U\cup\{y\}]$ with these fixed roots and boundary.
The family size tends to infinity uniformly over $\mathcal B$.

Write $x=X_u$ for the image of $u$ in the current assignment. Conditional on $X_U$ and $W_U=f$, the image $X_y$ is uniform on $N_G(x)$: expose the tree homomorphism from $u$ and use that $W_U$ depends only on $X_U$ and independent randomness. Unconditionally, the oriented edge $xX_y$ is uniform among the host edges of the prescribed orientation. Hence the probability that it is unregistered is $o(1)$.

If $xX_y$ is registered, let $\mathsf G$ be its group and choose the unique embedding $\varphi\in\mathsf G$ with $\varphi(y)=X_y$; otherwise put $\mathsf G=\dagger$. Each group has $K$ distinct images of $y$. Thus, for fixed $X_U$, $W_U=f$ and a group $\mathcal G$ that can be selected,
\begin{equation*}
	\PP(X_y=\varphi(y)\mid X_U,W_U=f,\mathsf G=\mathcal G)=\frac1K
	\qquad(\varphi\in\mathcal G).
\end{equation*}
This uniformity holds before conditioning on $(f,X_y)\in\mathcal B$ or on acceptance of the $U$-assignment.

For each fixed $X_U,f$, the registration bound implies that the
non-reference roots of the selected group meet $f$ with probability at most
$|R_U|\eps d/d_G(x)\le |R_U|\kappa\eps$. The reference root $x$ avoids $f$
whenever the sampled $U$-assignment is accepted, by the support condition on
$h_U$. Given $X_U,f,\mathsf G=\mathcal G$, each vertex of $I_0$ has distinct
images in the $K$ embeddings of $\mathcal G$. The probability that the
selected $I_0$-interior meets $f$ is therefore at most $|I_0||R_U|/K$.

Fix $X_U,f$ and a group whose root images are disjoint from $f$. Call an
embedding in this group eligible if its image $b$ of $y$ satisfies
$(f,b)\in\mathcal B$ and its $I_0$-interior avoids $f$. Suppose the group has
$k$ eligible embeddings, and select them. For each selected embedding, use
\cref{lem:packing} at $(f,b)$ to choose a $U$-embedding whose interior avoids
all selected $I_0$-interiors, all $I_0$-roots, and all previously chosen
$U$-interiors. Omit $b$ from this forbidden set, since it is the fixed
boundary image; the local embedding already keeps its interior disjoint
from $b$ and $f$. All other forbidden images are disjoint from the fixed
roots and boundary. There are only boundedly many such images, whereas
the available internally disjoint family tends to infinity uniformly in
$(f,b)\in\mathcal B$. The required choices therefore exist for large $n$.

Joining each chosen $U$-embedding to its selected $I_0$-embedding gives $k$
copies of $T$ with common roots and pairwise disjoint non-root images.
The edge $uy$ is supplied by the $U$-embedding. The shared reference root
has image $x$, but the final images of $u$ are newly chosen and avoid $x$.
The resulting graph is $T_R^k$, a contradiction. Consequently, every such
group has at most $k-1$ eligible embeddings.

\emph{Bounding the accepted mass.}
The uniform choice within each group gives an upper bound $(k-1)/K$ for
selecting an eligible embedding in a group whose roots avoid $f$. The
unregistered-edge and collision estimates above are unconditional bounds,
or bounds conditional only on $X_U,f$. Since $0\le h_U\le1$, each also
bounds the corresponding contribution to the unnormalised accepted mass
$\alpha_n$. Thus
\[
	\tau c_0\le\alpha_n\le o(1)+|R_U|\kappa\eps
	                  +\frac{|I_0||R_U|+k-1}{K}.
\]
First choose $\eps$ small, then fix $K$ large, and finally let $n\to\infty$.
This is a contradiction.
\end{proof}

\begin{lemma}\label{lem:component-choice}
In the same counterexample sequence, if $\varnothing\ne D\ne I$, some
component $C$ of $T[D]$ has exactly one edge to $I\setminus D$.
\end{lemma}

\begin{proof}
Contract each component of $T[D]$ and of $T[I\setminus D]$. The resulting
graph is a tree. Every vertex from $I\setminus D$ has degree at least two
by \cref{lem:one-boundary}. Hence a leaf comes from $D$, and its component
has the required property.
\end{proof}

\subsection{Two root neighbours and conditional resampling}\label{sec:two-roots}

\begin{figure}[t]
\centering
\begin{tikzpicture}[scale=0.95,
  root/.style={circle,fill=black,draw=black,inner sep=0pt,minimum size=4.4pt},
  nr/.style={circle,fill=white,draw=black,inner sep=0pt,minimum size=6pt},
  lab/.style={font=\small}]
  \draw[rounded corners=5pt,fill=gray!12] (-0.35,-0.5) rectangle (2.15,0.85);
  \node[lab] at (-0.02,-0.3) {$U$};
  \node[nr,label=below left:{$u$}] (u) at (0.55,0.4) {};
  \node[nr] (u2) at (1.5,0.2) {};
  \draw[thick] (u)--(u2);
  \foreach \x/\y in {-0.1/1.2, 0.4/1.35} {\draw (u)--(\x,\y); \node[root] at (\x,\y) {};}
  \foreach \x/\y in {1.35/1.35, 1.85/1.2} {\draw (u2)--(\x,\y); \node[root] at (\x,\y) {};}
  \draw[rounded corners=5pt,dashed,fill=blue!6] (2.75,-0.5) rectangle (4.75,0.85);
  \node[lab] at (4.55,-0.3) {$C$};
  \node[nr,label=below:{$y$}] (y) at (3.15,0.4) {};
  \node[nr] (y2) at (4.2,0.2) {};
  \draw[thick] (y)--(y2);
  \foreach \x/\y in {2.9/1.2, 3.4/1.35} {\draw (y)--(\x,\y); \node[root] at (\x,\y) {};}
  \foreach \x/\y in {4.0/1.35, 4.45/1.2} {\draw (y2)--(\x,\y); \node[root] at (\x,\y) {};}
  \draw[very thick] (y)--(u);
  \node[nr,label=below right:{$y'$}] (yp) at (1.0,-1.25) {};
  \draw (yp)--(u2);
  \node[lab,anchor=west] at (1.9,-1.3) {$Z=X_{B_U\setminus\{y\}}$};
\end{tikzpicture}
\caption{An old component $U$ and a pending component $C$, joined by the single boundary edge $yu$. The record $f=W_U$ consists of the images of the roots drawn at $U$; the record $z$ consists of the images of the remaining boundary vertices such as $y'$; here $b=X_y$. Schematic: other branches and root leaves are omitted; $y'$ is another boundary vertex outside $C$.}
\label{fig:interface}
\end{figure}
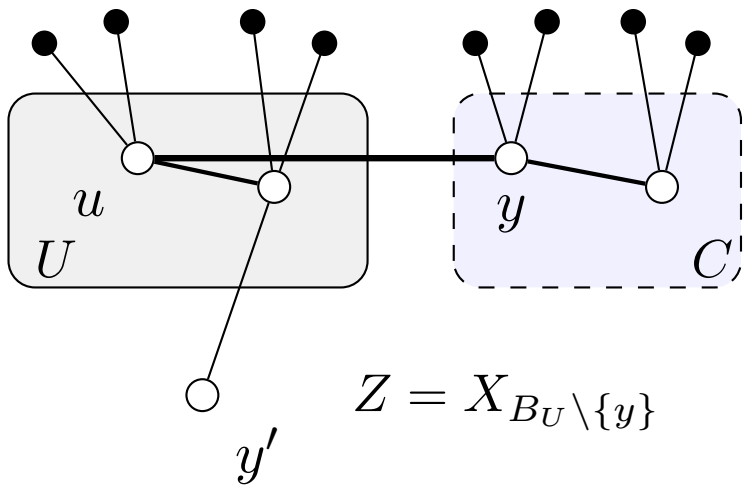

We now fix an old component $U$ of $T[I\setminus D]$ and a pending vertex $y\in B_U$,
and write $u$ for the neighbour of $y$ in $U$; see \cref{fig:interface}. Put
\[
 f=W_U,\qquad Z=X_{B_U\setminus\{y\}},\qquad b=X_y.
\]

For $a,b\in V(G)$, define
\begin{equation}\label{eq:posteriors}
 \begin{aligned}
 \pi_{f,z}(a)&=\PP(X_u=a\mid W_U=f,Z=z),\\
 \theta_{f,z}(b)&=\PP(X_y=b\mid W_U=f,Z=z),\\
 \sigma_f(b)&=\PP(X_y=b\mid W_U=f),
 \end{aligned}
\end{equation}
for $(f,z)$ and $(f,b)$ of positive probability. Since $Z$ is a function of $X$ on the
$u$-side of the edge $uy$ and $W_U$ is generated from $X_U$, the next identity holds.

\begin{lemma}[Interface law]\label{lem:interface}
For every $(f,z)$ and every $a,b\in V(G)$,
\begin{equation}\label{eq:interface-law}
 \PP\bigl(X_u=a,\,X_y=b\mid W_U=f,\,Z=z\bigr)
 =\pi_{f,z}(a)\,\frac{\ind_{\{ab\in E(G)\}}}{d_G(a)} .
\end{equation}
\end{lemma}

\begin{proof}
Root the exposure of $T[I]$ at $u$. By \cref{lem:tree-distribution}(iv) the branches of
$T[I]-u$ are conditionally independent given $X_u$, and $X_y$ is uniform on $N_G(X_u)$.
The component $U$ and the vertices of $B_U\setminus\{y\}$ lie outside the branch through
$y$, so $(W_U,Z)$ is a function of $X_u$, of the data on the other branches and of the
randomness used to generate $W_U$. It is therefore conditionally independent of $X_y$
given $X_u$. Hence
\[
 \PP\bigl(X_u=a,\,X_y=b\mid W_U=f,\,Z=z\bigr)
 =\PP(X_u=a\mid W_U=f,Z=z)\,\frac{\ind_{\{ab\in E(G)\}}}{d_G(a)},
\]
which is \eqref{eq:interface-law}.
\end{proof}

By \eqref{eq:interface-law} the conditional law of $X_y$ given $(W_U,Z)=(f,z)$ is
$\theta_{f,z}$, and by the same identity with $Z$ summed out, the conditional law of
$X_y$ given $W_U=f$ is $\sigma_f$.

For a triple $(f,z,b)$ with $\PP(W_U=f,Z=z,X_y=b)>0$ and
$\EE[h_U\mid W_U=f,Z=z,X_y=b]>0$ put
\begin{equation}\label{eq:accepted-posterior}
 \widehat\pi_{f,z,b}(a)
 =\frac{\EE\bigl[h_U\ind_{\{X_u=a\}}\mid W_U=f,Z=z,X_y=b\bigr]}
        {\EE\bigl[h_U\mid W_U=f,Z=z,X_y=b\bigr]}\qquad(a\in V(G)).
\end{equation}
This is a probability distribution on $V(G)$, supported on $N_G(b)$ by
\eqref{eq:interface-law} and condition (i) of \cref{def:phase}.

\begin{definition}[Conditional resampling]\label{def:simulation}
Fix $(f,b)$ with $\PP(W_U=f,X_y=b)>0$ and put
\[
 \Gamma_{f,b}=\bigl\{z:\PP(W_U=f,Z=z,X_y=b)>0,\
 \EE[h_U\mid W_U=f,Z=z,X_y=b]\ge\tau\bigr\}.
\]
Draw $Z'$ with the law of $Z$ given $W_U=f$ and $X_y=b$. If $Z'\in\Gamma_{f,b}$, draw
$a_1,a_2$ independently from $\widehat\pi_{f,Z',b}$; otherwise record the symbol $\dagger$.
The resulting subprobability kernel and reference kernel are
\begin{equation}\label{eq:simulation-kernels}
 Q(z',a_1,a_2\mid f,b)
 =\ind_{\Gamma_{f,b}}(z')\,\PP(Z=z'\mid W_U=f,X_y=b)\,
   \widehat\pi_{f,z',b}(a_1)\widehat\pi_{f,z',b}(a_2),
\end{equation}
\begin{equation}\label{eq:reference-kernels}
 Q_0(z',a_1,a_2\mid f)
 =\PP(Z=z'\mid W_U=f)\,\pi_{f,z'}(a_1)\pi_{f,z'}(a_2).
\end{equation}
\end{definition}

The total mass of $Q$ is the probability of success. On failure we will
generate the selected roots by ordinary independent trials, giving the
probability kernel in \eqref{eq:complete-kernel}.

\begin{lemma}[Resampling estimates]\label{lem:two-roots}
Fix $(f,b)$ with
$\PP(W_U=f,X_y=b)>0$ and $(z',a_1,a_2)$ with $Q(z',a_1,a_2\mid f,b)>0$.
\begin{enumerate}[label=\textup{(\roman*)},itemsep=2pt,topsep=2pt]
\item
 \begin{equation}\label{eq:simulation}
  Q(z',a_1,a_2\mid f,b)
  \le\frac{\kappa^2\,Q_0(z',a_1,a_2\mid f)}
           {\tau^2d^2\sigma_f(b)\,\theta_{f,z'}(b)} .
 \end{equation}
\item If in addition $\theta_{f,z'}(b)\ge\theta_{f,z}(b)$ and
 $\sigma_f(b)\ge\eps/n$, where $z$ is the actual value of $Z$, then
 \begin{equation}\label{eq:likelihood}
  \frac{\theta_{f,z}(b)}{\nu(b)}\,Q(z',a_1,a_2\mid f,b)
  \le\frac{\kappa^3}{2\tau^2\eps}\,p^{-2}Q_0(z',a_1,a_2\mid f).
 \end{equation}
\item For fixed $(f,b)$ let $\mu$ be the law of $Z$ given $W_U=f$ and $X_y=b$. Then
 \begin{equation}\label{eq:ordering-loss}
  \mu\Bigl(\Bigl\{z\in\Gamma_{f,b}:\mu\bigl(\{z'\in\Gamma_{f,b}:
  \theta_{f,z'}(b)\ge\theta_{f,z}(b)\}\bigr)<\eps\Bigr\}\Bigr)\le\eps .
 \end{equation}
\item
 \begin{equation}\label{eq:marginal-loss}
  \PP\bigl(\sigma_{W_U}(X_y)<\eps/n\bigr)
  =\sum_{f}\PP(W_U=f)\sum_{b:\,\sigma_f(b)<\eps/n}\sigma_f(b)\le\eps .
 \end{equation}
\item For every eligible tuple $z\in\Gamma_{f,b}$ and every $a\in V(G)$,
 \begin{equation}\label{eq:accepted-atom}
  \widehat\pi_{f,z,b}(a)\le\frac{\delta_n}{\tau},
 \end{equation}
and consequently any two independent draws from $\widehat\pi_{f,z,b}$ coincide with
probability at most $\delta_n/\tau$.
\end{enumerate}
\end{lemma}

\begin{proof}
(i) By \eqref{eq:accepted-posterior} and \eqref{eq:interface-law},
\[
 \widehat\pi_{f,z',b}(a)
 \le\frac{1}{\tau}\cdot
 \frac{\pi_{f,z'}(a)\,\ind_{\{ab\in E(G)\}}}{\theta_{f,z'}(b)\,d_G(a)}
 \le\frac{\pi_{f,z'}(a)}{\tau\,d_G(a)\,\theta_{f,z'}(b)},
\]
where the first inequality uses $\EE[h_U\mid W_U=f,Z=z',X_y=b]\ge\tau$ for $z'\in
\Gamma_{f,b}$ and $h_U\le1$. By Bayes' formula and \eqref{eq:interface-law}, the
conditional law of $Z$ given $W_U=f$ and $X_y=b$ satisfies
\[
 \PP(Z=z'\mid W_U=f,X_y=b)
 =\PP(Z=z'\mid W_U=f)\,\frac{\theta_{f,z'}(b)}{\sigma_f(b)},
\]
because $\PP(Z=z',X_y=b\mid W_U=f)=\PP(Z=z'\mid W_U=f)\,\theta_{f,z'}(b)$ by
\eqref{eq:interface-law}. Substituting the two displays into \eqref{eq:simulation-kernels}
gives
\[
 Q(z',a_1,a_2\mid f,b)
 \le\frac{Q_0(z',a_1,a_2\mid f)}{\sigma_f(b)\,\theta_{f,z'}(b)\,
 \tau^2d_G(a_1)d_G(a_2)},
\]
and $d_G(a_i)\ge\delta(G)\ge d/\kappa$ gives \eqref{eq:simulation}.

(ii) Multiplying \eqref{eq:simulation} by $\theta_{f,z}(b)/\nu(b)$ and using
$\theta_{f,z'}(b)\ge\theta_{f,z}(b)$,
\[
 \frac{\theta_{f,z}(b)}{\nu(b)}Q(z',a_1,a_2\mid f,b)
 \le\frac{\kappa^2Q_0(z',a_1,a_2\mid f)}{\tau^2d^2\sigma_f(b)\,\nu(b)} .
\]
Now $\nu(b)\ge2/(\kappa n)$ by \eqref{eq:nu} and $\sigma_f(b)\ge\eps/n$, so
$\sigma_f(b)\nu(b)\ge2\eps/(\kappa n^2)$ and
\[
 \frac{\kappa^2}{\tau^2d^2\sigma_f(b)\nu(b)}
 \le\frac{\kappa^3n^2}{2\tau^2\eps d^2}
 =\frac{\kappa^3}{2\tau^2\eps}\,p^{-2},
\]
because $p=d/n$.

(iii) Group the elements of $\Gamma_{f,b}$ with equal $\theta_{f,z}(b)$, and order the
groups so that $\theta_{f,z}(b)$ decreases. For a group, let the cumulative mass
be the mass of all groups up to and including it. The groups with cumulative mass
less than $\eps$ form an initial segment, of total mass less than $\eps$.
This proves \eqref{eq:ordering-loss}.

(iv) Decompose the event according to the value of $W_U$. For fixed $f$ the inner sum
runs over at most $n$ values of $b$, because $b\in V(G)$ and $|V(G)|=n$, and each term is
less than $\eps/n$. So the inner sum is less than $\eps$, and summing over $f$ with
weights $\PP(W_U=f)$ gives \eqref{eq:marginal-loss}.

(v) Since $(f,z,b)$ specifies $(W_U,X_{B_U})$, the phase atom bound and
\eqref{eq:accepted-posterior} give
\[
 \widehat\pi_{f,z,b}(a)
 \le\frac{\EE[h_U\ind_{\{X_u=a\}}\mid W_U=f,Z=z,X_y=b]}{\tau}
 \le\frac{\delta_n}{\tau}.
\]
Two independent draws therefore coincide with probability
$\sum_a\widehat\pi_{f,z,b}(a)^2\le\max_a\widehat\pi_{f,z,b}(a)\le\delta_n/\tau$.
\end{proof}

\subsection{A component with one boundary edge}\label{sec:recovery}

Suppose either that $D=I$ and $C=I$, or that $C$ is a component of $T[D]$ joined
by a single edge $yu$ to an old component $U$ of $T[I\setminus D]$, with $y\in C$
and $u\in U$. The existence of such a $C$ in a counterexample sequence will follow from
\cref{lem:one-boundary,lem:component-choice}. In the latter case $B_C=\{u\}$ and
$B_U\cap C=\{y\}$. Select two distinct roots at $y$.

Keep the joint law of $X_I$ and all old root blocks. Replace the ordinary trials
for the two selected roots by the resampling procedure of \cref{def:simulation}. On failure,
generate the two roots independently and uniformly from $N_G(X_y)$. Thus their
complete kernel is
\begin{equation}\label{eq:complete-kernel}
 K^{\rm new}(a_1,a_2\mid f,b)=\sum_{z'}Q(z',a_1,a_2\mid f,b)+(1-\|Q(\cdot\mid f,b)\|)
 \frac{\ind_{\{ba_1,ba_2\in E(G)\}}}{d_G(b)^2}.
\end{equation}
Retain the success flag and $z'$ as auxiliary variables. All other roots at $D$
use ordinary independent trials. Each root is generated once. The new trials
read $L$ and fresh randomness, and do not read the actual interiors of old
components. Until the kernels are updated, $\PP$ denotes this extended law.
For $D=I$ no resampling is needed.

\begin{lemma}[External data]\label{lem:outside}
In the one-edge case, let $O$ consist of $W_{I\setminus C}$ and $X_{D\setminus C}$,
before generating roots at $C$. For $b=X_y$, $f=W_U$ and
$z=X_{B_U\setminus\{y\}}$, its law satisfies
\begin{equation}\label{eq:outside-factor}
 \PP(X_C=x_C,O=o)=\PP(X_C=x_C)\PP(O=o)
                 \frac{\theta_{f,z}(b)}{\nu(b)}.
\end{equation}
\end{lemma}

\begin{proof}
Write $O=(f,z,O_0)$, where $O_0$ contains the remaining coordinates.
Deleting the edge $yu$ separates $C$ from every coordinate of $O$.
The tree homomorphism law and the local root kernels therefore give
\[
 \PP(O=o\mid X_C=x_C)=\PP(O=o\mid X_y=b).
\]
Within the other side of this edge, $B_U\setminus\{y\}$ separates $U$
from all vertices outside $U\cup B_U$. Once $Z=z$ is fixed, the root
kernels and ordinary root trials contributing to $O_0$ use only data in
these farther components. Their randomness is independent of the
randomness generating $W_U$. The tree factorisation thus gives
\[
 \PP(X_y=b\mid W_U=f,Z=z,O_0)
 =\PP(X_y=b\mid W_U=f,Z=z)=\theta_{f,z}(b).
\]
Since $X_y$ has marginal law $\nu$, Bayes' formula yields
\[
 \PP(O=o\mid X_y=b)=\PP(O=o)\frac{\theta_{f,z}(b)}{\nu(b)}.
\]
Combining these identities proves \eqref{eq:outside-factor}.
\end{proof}

Adjoin independent uniform random variables $V_J$ for all old components and
accept component $J$ when $V_J\le h_J(X_J,W_J,X_{B_J})$.

\begin{definition}[Acceptance event]\label{def:acceptance}
Let $\mathcal A$ be the event that $\mathcal E$ holds, every old component is
accepted, and $(X_I,W)$ is a class-preserving embedding of $T$. In the one-edge
case, require in addition a successful resampling and
\[
 \theta_{f,Z'}(X_y)\ge\theta_{f,Z}(X_y),\qquad \sigma_f(X_y)\ge\eps/n.
\]
\end{definition}

\begin{lemma}[Positive mass]\label{lem:acceptance-mass}
For a sufficiently small fixed $\eps>0$, there is $c_A>0$ such that
$\PP(\mathcal A)\ge c_A$ for all large $n$.
\end{lemma}
\begin{proof}
Write $s$ for the number of old components and $\iota=1$ if there is an interface, $\iota=0$ otherwise. Given $L$, the old interiors are independent, and each $X_J$ has its law given $(W_J,X_{B_J})$. The new root trials use fresh randomness and depend only on $L$; the old acceptance coins are also independent. Thus, the old interiors and their acceptance decisions are independent between
components and independent of the new trials. On $\mathcal E$, each old component has conditional acceptance probability at least $\tau$.

The ordering and marginal losses in \cref{lem:two-roots}(iii)--(iv) remove at most $2\eps$ from the actual $L$-records. On each remaining tuple in $\mathcal E$, the successful comparison has conditional probability at least $\eps$ when $\iota=1$, and probability one when $\iota=0$. Hence the probability of these conditions and acceptance of all old components is at least $(c_0-2\eps)\tau^s\eps^\iota$.

It remains to impose global injectivity. For $v\in J$, conditioning on $L$ and acceptance of the old component $J$ gives
\begin{equation*}
	\PP(X_v=a\mid L,\ J\text{ accepted})
	=\frac{\EE[h_J\ind_{\{X_v=a\}}\mid W_J,X_{B_J}]}
	{\EE[h_J\mid W_J,X_{B_J}]}
	\le\frac{\delta_n}{\tau}
	\qquad\text{on }\mathcal E.
\end{equation*}
The local assignment is already an embedding by the support condition. Conditionally on $L$, the accepted old interiors remain independent of one another and of the new trials. Given an eligible resampling tuple, the two resampled roots are independent and each has atoms at most $\delta_n/\tau$. Ordinary root trials
have atoms at most $\kappa/d$. On $\mathcal E$, all coordinates already present in $L$ are distinct. A union bound over the finitely many pairs therefore bounds every remaining unwanted collision by $O_{T,\kappa,\tau}(\delta_n+1/d)$. The edges to the new roots hold by their kernels; all other edges hold by the old support conditions and the tree homomorphism law. Thus
\begin{equation}\label{eq:positive-mass}
 \PP(\mathcal A)\ge(c_0-2\eps)\tau^s\eps^\iota
                -O_{T,\kappa,\tau}(\delta_n+1/d)>c_A
\end{equation}
for a fixed positive $c_A$, after choosing $\eps<c_0/4$.
\end{proof}

\begin{lemma}[Joint prediction bound]\label{lem:component-recovery}
For any functions $g_n:V(G)^R\to V(G)^C$,
\begin{equation}\label{eq:component-recovery}
 \PP(\mathcal A,\ X_C=g_n(W))
 \le\frac{C_0}{n^{|C|}p^{e_C}}\le C_0M^{-|C|},
\end{equation}
where $C_0$ depends on the fixed tree and phase constants.
\end{lemma}

\begin{proof}
For $D=I$, this follows from \cref{lem:initial-recovery}. Otherwise, construct a reference probability measure $\mathbb Q$ as follows. First sample $O$ from its marginal law. Given its coordinate $f$, sample $(z',a_1,a_2)$ using $Q_0(\cdot\mid f)$. Sample every other root at $C$ independently and uniformly from its prescribed class, and denote their images by $w_{\rm rest}$. The resulting record is $r=(o,z',a_1,a_2,w_{\rm rest})$. This procedure has total mass one and does not read a candidate value $x_C$. The record determines $W$, and hence the input of $g_n$.

Fix $x_C,r$. On $\mathcal A$, combine \eqref{eq:outside-factor} with \cref{lem:two-roots}(ii). The external likelihood and the resampling kernel together are bounded by a constant times $p^{-2}$ times their reference factors. Put $r_C=\sum_{v\in C}d_R(v)$, so $e_C=|C|-1+r_C$. Each of the $r_C-2$ ordinary roots has probability at most $\kappa/d$, so its density relative to the uniform law on its class is at most $\kappa/p$. By \cref{lem:tree-distribution}(v), the atom at $x_C$ is at most
$2\kappa^{|C|}/(nd^{|C|-1})$. Acceptance coins and embedding restrictions only decrease mass. Hence the joint atoms satisfy
\begin{equation}\label{eq:joint-domination}
 \PP(\mathcal A,X_C=x_C,r)
 \le\frac{C_0}{nd^{|C|-1}}p^{-2}
      p^{-(r_C-2)}\mathbb Q(r)
 =\frac{C_0}{n^{|C|}p^{e_C}}\mathbb Q(r).
\end{equation}
Each reference record $r$ determines one candidate tuple
$x_C=g_n(W(r))$. Substituting this tuple and summing
\eqref{eq:joint-domination} over $r$ gives the first inequality, since
$\sum_r\mathbb Q(r)=1$. Finally, $e_C\le\lambda|C|$ and $p\le1$ give
$n^{|C|}p^{e_C}\ge (np^\lambda)^{|C|}=M^{|C|}$, proving the second.
\end{proof}

\subsection{Updating the local kernels}\label{sec:update}

\begin{lemma}[Kernel update]\label{lem:kernel-update}
Suppose $D'\subseteq D$ and functions $g_n$ satisfy
\[
 \mathcal H=\mathcal A\cap\{X_{D'}=g_n(W)\},\qquad \PP(\mathcal H)\ge c_1>0,
\]
and, for every $v\in I\setminus D'$,
\begin{equation}\label{eq:unselected}
 \sup_{q_n}\PP(\mathcal H,X_v=q_n(W))=o(1).
\end{equation}
Then, along the current sequence, there is a phase with pending set $D'$.
\end{lemma}

\begin{proof}
\emph{The new root kernels.}
Every new component $J$ of $T[I\setminus D']$ is a union of whole old
components and newly included vertices of $D\setminus D'$. Given $x_J$, first
generate the old blocks with their kernels $K_U$. Then generate the roots at
each newly included vertex, using ordinary trials except for the selected
pair, when present, for which use the complete kernel \eqref{eq:complete-kernel}. If its
parent $y$ belongs to $J$, its input $W_U$ belongs to an old component entirely
contained in $J$, because $yu$ is an edge. Sum out all auxiliary variables.
This defines a kernel $K'_J(w_J\mid x_J)$ depending only on $x_J$, and
\begin{equation}\label{eq:kernel-update}
 \sum_{w_J}K'_J(w_J\mid x_J)=1.
\end{equation}
If $y\in D'$, discard both selected trials and their auxiliaries. More generally,
discard all trials at $D'$, and regenerate those roots by ordinary independent
steps. The law $\PP'$ so obtained has the same joint marginal on
$(X_I,W_{I\setminus D'})$ as the extended law $\PP$. Given $X_I$, its new blocks
are independent by the generation procedure. No acceptance or comparison
condition is imposed on these kernels.

\emph{The new local weights.}
For each new component define, under the original extended law $\PP$,
\[
 \widetilde h_J=\PP(\mathcal H\mid X_J,W_J,X_{B_J}).
\]
Set $\widetilde h_J=0$ on local tuples of probability zero.
Evaluate $\widetilde h_J$ under $\PP'$ as a function of its local coordinates;
probabilities involving $\mathcal H$ below are computed under $\PP$.
Since $(X_J,W_J,X_{B_J})$ has the same joint marginal under both laws,
the tower property gives, for every $v\in J$ and $a\in V(G)$,
\begin{equation}\label{eq:subatom-projection}
 \EE'[\widetilde h_J\ind_{\{X_v=a\}}\mid W_J,X_{B_J}]
 =\PP(\mathcal H,X_v=a\mid W_J,X_{B_J}).
\end{equation}
Since $\mathcal H$ consists of embeddings of the whole $T$, the local support condition holds for $\widetilde h_J$.

Let $t_J=t_J(W_J,X_{B_J})$ be the maximum on the left of
\eqref{eq:subatom-projection}, over $v\in J$ and $a\in V(G)$. For each $v\in J$, choose a maximiser $a_v^*(w_J,x_{B_J})$ of the right-hand side. Since $B_J\subseteq D'$, on $\mathcal H$ this maximiser equals $q_v(W)=a_v^*\bigl(W_J,g_n(W)_{B_J}\bigr)$.

The marginal of $(W_J,X_{B_J})$ is the same under both laws. Hence
\begin{equation*}
	\begin{aligned}
		\EE't_J
		&\le\sum_{v\in J}\EE\!\left[\max_a
		\PP(\mathcal H,X_v=a\mid W_J,X_{B_J})\right]\\
		&=\sum_{v\in J}\PP(\mathcal H,X_v=q_v(W))=o(1)
	\end{aligned}
\end{equation*}
by \eqref{eq:unselected}.

\emph{Truncation and a positive conditional mean.}
Choose $\eta_n\to0$ bounding these expectations for all $J$,
and let $\delta'_n=\sqrt{\eta_n}+1/n$. Define $h'_J=\widetilde h_J\ind_{\{t_J\le\delta'_n\}}$.

By Markov's inequality, removing the tuples with $t_J>\delta'_n$ removes at most $m\eta_n/\delta'_n=o(1)$ of the mass of $\mathcal H$. On every other tuple, $h'_J$ has weighted conditional atoms at most $\delta'_n$ and $\EE'[h'_J\mid W_J,X_{B_J}]=\PP(\mathcal H\mid W_J,X_{B_J})$. Write $\beta_J=\PP(\mathcal H\mid W_J,X_{B_J})$. For every $a>0$,
\begin{equation*}
	\PP(\mathcal H,\beta_J<a)=\EE[\beta_J\ind_{\{\beta_J<a\}}]\le a.
\end{equation*}
Take $a=c_1/(4m)$. Let $\mathcal F_n$ be the event that the coordinates of $(X_{D'},W_{I\setminus D'})$ are distinct and that
$t_J\le\delta'_n$ and $\beta_J\ge a$ for every new component $J$.
Since $B_J\subseteq D'$, this event depends only on the retained coordinates. On $\mathcal H$ these coordinates are distinct, and the preceding estimates give, for all large $n$,
\begin{equation*}
	\PP(\mathcal H\cap\mathcal F_n)
	\ge c_1-\frac{m\eta_n}{\delta'_n}-ma
	\ge\frac{c_1}{2}.
\end{equation*}
The retained coordinates have the same marginal under $\PP$ and $\PP'$, so
\begin{equation*}
	\PP'(\mathcal F_n)=\PP(\mathcal F_n)
	\ge\PP(\mathcal H\cap\mathcal F_n)\ge\frac{c_1}{2}.
\end{equation*}
On $\mathcal F_n$, we have $\EE'[h'_J\mid W_J,X_{B_J}]=\beta_J\ge a$ for every $J$. Thus the event in \eqref{eq:phase-event} for the new data has probability at least $c_1/2$. Together with the support and conditional atom bounds already proved, this gives a new phase with $\tau'=c_1/(4m)$, $c'_0=c_1/2$ and $\delta'_n\to0$.
\end{proof}
\section{Proof of \texorpdfstring{\cref{thm:main}}{Theorem 1.3}}\label{sec:proof}

\subsection{Reducing the pending set}\label{sec:step}

\begin{lemma}\label{lem:maximal-set}
For the component $C$ of \cref{lem:component-choice}, or $C=I$ when $D=I$, there is,
after passing to a subsequence, a proper subset $D'\subsetneq D$ satisfying the
hypotheses of \cref{lem:kernel-update}.
\end{lemma}

\begin{proof}
Choose a set $D'\subseteq I$ of largest cardinality for which some sequence of functions $g_n(W)$ has 
\begin{equation*}
	\limsup_{n\to\infty}\PP(\mathcal A,X_{D'}=g_n(W))>0.
\end{equation*}
The empty set is available by \cref{lem:acceptance-mass}. Pass to a
subsequence on which $\mathcal H=\mathcal A\cap\{X_{D'}=g_n(W)\}$ has probability at least a fixed $c_1>0$.

No vertex in an old component $J$ can belong to $D'$. Let
\(\mathscr F=\sigma\bigl(W,X_D,\text{the resampling flag},Z'\bigr)\),
where the resampling flag and $Z'$ are omitted when no resampling is used; equivalently, $\mathscr F$ is generated by $L$, the root images generated at $D$, and these auxiliary variables. Hence $W$, and therefore every predictor $q_n(W)$, is $\mathscr F$-measurable. By the conditional-independence observation following \eqref{eq:phase-conditioning}, conditionally on $\mathscr F$, the law of $X_J$ is the same as its law given $(W_J,X_{B_J})$. Since $\mathcal A$ requires acceptance of $J$, integration of its independent acceptance coin gives, for $v\in J$, using $\tau\le1$,
\begin{equation}\label{eq:old-recovery}
 \PP(\mathcal A,X_v=q_n(W))
 \le\EE\!\left[\EE[h_J\ind_{\{X_v=q_n(W)\}}\mid\mathscr F]\right]
 \le\delta_n\le\delta_n/\tau.
\end{equation}
Thus $D'\subseteq D$. By \cref{lem:component-recovery}, $C$ cannot be
contained in $D'$, so this inclusion is proper.

For every unselected $v$, the best prediction of $X_v$ on $\mathcal H$
has mass $o(1)$. Otherwise choose, for each root record, a maximising predictor along
a further subsequence; together with $g_n$ it determines $D'\cup\{v\}$
on a set of positive mass, contradicting maximality. This is precisely
\eqref{eq:unselected}.
\end{proof}

\begin{lemma}\label{lem:step}
Under the outer induction hypothesis, any phase with $D\ne\varnothing$
in a counterexample sequence has, on a subsequence, a successor phase
with a proper subset of $D$.
\end{lemma}

\begin{proof}
If $D=I$, take $C=I$. Otherwise use
\cref{lem:one-boundary,lem:component-choice}. Apply
\cref{lem:acceptance-mass}, \cref{lem:component-recovery} and
\cref{lem:maximal-set}, and then
\cref{lem:kernel-update}.
\end{proof}

\subsection{Completion}\label{sec:completion}

\begin{proof}[Proof of \cref{prop:embedding}]
For $m=1$, $T$ is a star with $r=d_R(v)$ roots and $r\le\lambda$.
The initial phase can be reduced with $C=I$, using
\cref{lem:initial-recovery}, \cref{lem:maximal-set} and \cref{lem:kernel-update}; no smaller
tree or boundary exclusion is needed. The terminal argument below then
proves this base case.

For $m>1$, assume the proposition for all smaller trees and suppose a
counterexample sequence exists. Start with the initial phase $D=I$.
Repeatedly apply \cref{lem:step}, passing to subsequences as required.
At most $m$ reductions give $D=\varnothing$. Each phase has its own fixed
positive constants $\tau,c_0$ and an atom bound tending to zero; there
are only finitely many reductions.

In the terminal phase the only component is $I$ and $B_I=\varnothing$. Choose a root record $w$ attained on the phase event. Its coordinates are distinct and $\EE[h_I\mid W_I=w]\ge\tau$. By \cref{lem:packing}, there are at least $\tau/(m^2\delta_n)$ embeddings of $T$ with roots $w$ and pairwise disjoint non-root images. This number tends to infinity, so for large $n$ these embeddings contain $T_R^k$. This contradiction completes the induction on $m$.
\end{proof}

\subsection{Deduction of the main theorem}\label{sec:deduce}

\begin{proof}[Proof of \cref{thm:main}]
Put $\rho=e(T)/m$. Since $|R|\ge2m$, we have $\rho\ge3-1/m>1$.
By \cref{lem:balance}, the tree is $\rho$-admissible. Fix $k$ and put $\eta=1-1/\rho\in(0,1)$. Let $n_0,M_0$ be supplied by \cref{prop:embedding} with $\kappa=1$, $\lambda=\rho$ and one of the two class correspondences. Let $\beta=\beta(\eta)$ be supplied by \cref{lem:regularisation}, and choose a fixed $C>0$ such that $(2\beta C)^\rho\ge M_0$.

For sufficiently large $N$, any graph $G_0$ with $e(G_0)\ge C N^{2-1/\rho}$ has, by \cref{lem:regularisation}, a bipartite regular subgraph $G$ with
\begin{equation*}
	n\ge N^\beta\ge n_0,\qquad d=\frac{2e(G)}n\ge2\beta C n^\eta.
\end{equation*}
Here the threshold for $N$ is chosen after $C$ is fixed, so it includes $N_0(\eta,C)$. It follows that
\begin{equation*}
	np^\rho=n(d/n)^\rho\ge(2\beta C)^\rho\ge M_0.
\end{equation*}
The embedding proposition gives a copy of $T_R^k$ in $G$ and hence in $G_0$. Thus $\ex(N,T_R^k)=O_{T,k}(N^{2-1/\rho})$.
\end{proof}
\section{Applications}\label{sec:applications}

We begin with the proof of the density criterion in \cref{cor:density}.

\begin{proof}[Proof of \cref{cor:density}]
Balancedness gives $d_T(v)\ge\rho$ for every $v\in I$. Hence
\begin{equation*}
	d_R(v)=d_T(v)-d_{T[I]}(v)\ge\rho-\Delta(T[I])>1.
\end{equation*}
Since $d_R(v)$ is an integer, it is at least two. The conclusion follows from
\cref{cor:order}.
\end{proof}

The rest of the section gives further applications of \cref{thm:main}, including the
standard construction of Bukh and Conlon, and closes with a comparison with earlier
results.

\subsection{Equal numbers of root neighbours}\label{sec:uniform}

\begin{corollary}[Equal numbers of root neighbours]\label{cor:uniform}
Let $F$ be a tree with $m\ge1$ vertices, let $r\ge2$ be an integer, and let $T$ be obtained
from $F$ by attaching $r$ new leaves to each vertex. Let $R$ be the set of attached leaves.
Then $(T,R)$ is balanced with density $r+1-1/m$, and for every fixed $k\ge1$,
\[
 \ex(n,T_R^k)=O_{F,r,k}\bigl(n^{2-m/(m(r+1)-1)}\bigr).
\]
\end{corollary}

\begin{proof}[Proof of \cref{cor:uniform}]
The attached leaves are precisely the leaves of $T$, and every non-root
vertex has $r$ root neighbours. Counting edges gives
\[
 e(T)=m(r+1)-1,\qquad \rho=r+1-1/m.
\]
For non-empty $S\subseteq I=V(F)$, let $c(S)$ be the number of components of
$F[S]$. Then
\[
 e_S=(r+1)|S|-c(S),\qquad
 \rho|S|-e_S=c(S)-|S|/m\ge0.
\]
Thus $(T,R)$ is balanced by \cref{lem:balance}, and \cref{thm:main} gives the
claimed exponent $2-m/(m(r+1)-1)$.
\end{proof}

\subsection{Trees of height two}\label{sec:height-two}

\begin{definition}\label{def:height-two}
Let $h\ge1$, $s\ge2$ and $t\ge2$. Let $y$ be a vertex with $h$ neighbours $z_1,\dots,z_h$.
Attach $s$ new leaves to each $z_i$ and $t$ new leaves to $y$, and let $R$ be the set of the
$hs+t$ attached leaves. The resulting rooted tree is denoted $H_{h,s,t}$; thus
$I=\{y,z_1,\dots,z_h\}$ and $m=h+1$.
\end{definition}

Counting the $h$ edges $yz_i$, the $hs$ edges at the $z_i$ and the $t$ edges at $y$ gives
$e(H_{h,s,t})=h(s+1)+t$; since $R$ is independent,
\begin{equation}\label{eq:height-two-density}
 \rho=\frac{e(H_{h,s,t})}{m}=\frac{h(s+1)+t}{h+1}.
\end{equation}

\begin{lemma}[Balance of $H_{h,s,t}$]\label{lem:height-two-balance}
For integers $h\ge1$, $s\ge2$ and $t\ge2$, the tree $(H_{h,s,t},R)$ of
\cref{def:height-two} is balanced if and only if
\begin{equation}\label{eq:height-two-balance}
 t-1\le s\le h+t .
\end{equation}
\end{lemma}

\begin{proof}
In the notation of Jiang, Jiang and Ma~\cite[Proposition~1.1]{JJM22}, the rooted tree
$H_{h,s,t}$ is $T_{s,h,t}$, with the same root set. Substituting $(s,h,t)$ for their
parameters $(s,t,s')$ gives $t-1\le s\le h+t$; their excluded case $(h,t)=(1,0)$
does not arise since $t\ge2$.
\end{proof}

\begin{corollary}\label{cor:height-two}
Let $h\ge1$, $s\ge2$ and $t\ge2$ satisfy $t-1\le s\le h+t$. Then the tree
$(H_{h,s,t},R)$ of \cref{def:height-two} is balanced with density
$\rho=\bigl(h(s+1)+t\bigr)/(h+1)$ and
\[
 \ex\bigl(n,(H_{h,s,t})_R^k\bigr)=O_{h,s,t,k}\bigl(n^{2-(h+1)/(h(s+1)+t)}\bigr)
\]
for every fixed positive integer $k$.
\end{corollary}

\begin{proof}[Proof of \cref{cor:height-two}]
Balancedness is \cref{lem:height-two-balance}, whose condition is
\eqref{eq:height-two-balance}. A vertex of $R$ has degree one in $T$, while
$d_T(y)=h+t\ge3$ and $d_T(z_i)=s+1\ge3$ for every $i$, so $R$ is the leaf set of $T$.
Since $d_R(y)=t\ge2$ and $d_R(z_i)=s\ge2$, the two hypotheses of \cref{thm:main} hold, and
its exponent is $2-1/\rho=2-(h+1)/(h(s+1)+t)$ by \eqref{eq:height-two-density}.
\end{proof}

If $s\ge t+1$ and $h=s-t$, then \eqref{eq:height-two-density} gives
\begin{equation*}
	\rho=\frac{(s-t)(s+1)+t}{s-t+1}=\frac{s(s-t+1)}{s-t+1}=s,
\end{equation*}
and \eqref{eq:height-two-balance} holds with $s=h+t$ and $t-1<s$. Hence
\cref{cor:height-two} gives
\begin{equation*}
	\ex\bigl(n,(H_{s-t,s,t})_R^k\bigr)=O_{s,t,k}\bigl(n^{2-1/s}\bigr)
\end{equation*}
for every fixed $k\ge1$. This is the boundary case of the balanced range in which $h$ is
as small as the condition $s\le h+t$ permits.

\subsection{Adding root leaves}\label{sec:added-roots}

\begin{corollary}\label{cor:added-roots}
Let $(T,R)$ be a balanced tree rooted at its leaves with $d_R(v)\ge2$ for every $v\in I$ and
density $\rho$. Let $q\ge0$ be an integer, and obtain $(T^{(q)},R^{(q)})$ by attaching
$q$ new leaves to every $v\in I$, with $R^{(q)}$ the union of $R$ and all new leaves. Then
$(T^{(q)},R^{(q)})$ is balanced with density $\rho+q$ and
\[
 \ex\bigl(n,(T^{(q)})_{R^{(q)}}^k\bigr)=O_{T,q,k}\bigl(n^{2-1/(\rho+q)}\bigr)
\]
for every fixed positive integer $k$.
\end{corollary}

\begin{proof}[Proof of \cref{cor:added-roots}]
The non-root set remains $I$, and $R^{(q)}$ is the leaf set of $T^{(q)}$.
The density is $\rho^{(q)}=(e(T)+q|I|)/|I|=\rho+q$. For every $S\subseteq I$,
\begin{equation}\label{eq:added-roots}
 e_S^{(q)}=e_S+q|S|\le(\rho+q)|S|.
\end{equation}
Thus $(T^{(q)},R^{(q)})$ is balanced by \cref{lem:balance}. Since
$d_{R^{(q)}}(v)=d_R(v)+q\ge2$, the claimed bound follows from
\cref{thm:main}.
\end{proof}

\subsection{The Bukh--Conlon trees}\label{sec:bc-trees}

Let $T_{a,b}$ be the standard balanced rooted tree of
\cite[Definition~1.5 and Lemma~1.3]{BC18}. It has $a$ non-root vertices and $b$
edges, so its density is $b/a$. We use only the recursive rule: for
$b\ge2a-1$, the tree $T_{a,b}$ is obtained from $T_{a,b-a}$ by attaching a
rooted leaf to every non-root vertex. Take $a\ge2$ below; the case $a=1$
is already covered by \cref{cor:uniform}.

For $b\ge3a-1$ we have $b-a\ge2a-1$, so the recursive clause applies to $T_{a,b-a}$ as well. Every non-root vertex of $T_{a,b}$ therefore receives a rooted leaf when $T_{a,b}$ is formed from $T_{a,b-a}$, and had already received one when $T_{a,b-a}$ was formed from $T_{a,b-2a}$; hence $d_R(v)\ge2$ for every $v\in I$. The root set is the leaf set by construction, so the two hypotheses of \cref{thm:main} are satisfied and
\begin{equation*}
	\ex\bigl(n,(T_{a,b})_R^k\bigr)=O_{a,b,k}\bigl(n^{2-a/b}\bigr)
\end{equation*}
for every fixed $k\ge1$. By \cite[Lemma~1.2]{BC18} the matching lower bound holds for all sufficiently large fixed $k$, so for those $k$ the exponent $2-a/b$ is attained.

\begin{proof}[Proof of \cref{cor:rational-exponents}]
For rational $\alpha\in[5/3,2)$, choose integers $a\ge2$ and $b$ with $a/b=2-\alpha$. Then $b\ge3a$. The preceding construction and \cref{cor:order} give a bipartite graph $H=(T_{a,b})_R^k$, for a sufficiently large fixed $k$, with $\ex(n,H)=\Theta_H(n^\alpha)$.

For $\alpha=2-m/(3m-1)$ with $m\ge1$, attach two root leaves to each vertex of an $m$-vertex tree. By \cref{cor:uniform}, the resulting rooted tree is balanced with density $3-1/m$. Combining its upper bound with \cref{thm:bc} gives $\ex(n,T_R^k)=\Theta_{T,k}(n^\alpha)$ for every sufficiently large fixed $k$. Fixing one such $k$ and setting $H=T_R^k$ proves the assertion.
\end{proof}

These are exactly the exponents $2-1/\rho$ in the matching bounds of
\cref{cor:order} for sufficiently large fixed $k$. Indeed, write $m=|I|$.
Since $e(T)=m+|R|-1$ and $|R|\ge2m$, the inequality
$\rho<3$ forces $2m\le|R|<2m+1$, so $|R|=2m$ and $\rho=3-1/m$.
Every such density is realised by \cref{cor:uniform} with $r=2$, while every
rational density $\rho\ge3$ is realised by the standard trees above.

\subsection{Comparison with known results}\label{sec:comparison}

For $m=1$, \cref{cor:uniform} gives $T_R^k=K_{r,k}$ and the classical bound
$\ex(n,K_{r,k})=O_{r,k}(n^{2-1/r})$ of \cite{KST54}.

Let $D_s$ be the double star whose two non-root vertices each carry $s\ge2$ root leaves. Its density is $s+1/2$. Jiang, Ma and Yepremyan \cite[Theorem~1.6]{JMY22} prove $\ex(n,H_{s,u})=O(n^{2-2/(2s+1)})$ for their generalised cube when $u\ge s$. This gives the same upper bound for $(D_s)_R^k$. Indeed, write the two matchings of $H_{s,u}$ as $a_ib_i$ $(1\le i\le s)$ and $c_jd_j$ $(1\le j\le u)$, with all edges $a_id_j$ and $b_ic_j$. Map the two root classes of $D_s$ to $\{a_i\}$ and $\{b_i\}$, and the centres of its $j$th copy to $d_j$ and $c_j$. For $u\ge\max\{s,k\}$, this embeds $(D_s)_R^k$.

For $F=K_{1,h}$, \cref{cor:uniform} attaches $r$ roots to every vertex, including the centre, and gives density
\begin{equation*}
	\rho=r+1-\frac1{h+1}.
\end{equation*}
This is the construction of Kang, Kim and Liu. The following
table records the parameter correspondences for this case and for
$H_{h,s,t}$ of \cref{def:height-two}.

\begin{center}
\small
\begin{tabular}{lll}
\toprule
Source & Parameters there & Parameters here \\
\midrule
\cite[Lemma~3.2]{KKL21} & $(s,t,\ell)$ & $(r+1,h+1,k)$ \\
\cite[Theorem~1.2]{JJM22} & $(s,t,s')$ & $(s,h,t)$ \\
\cite[Theorem~3.1]{CJ22} & $(r,s,s')$ & $(h,s,t)$ \\
\bottomrule
\end{tabular}
\end{center}

The upper bound in \cite[Lemma~3.2]{KKL21} agrees with $2-1/\rho=2-(h+1)/((r+1)(h+1)-1)$. Their matching-order theorem requires the blow-up parameter to be sufficiently large.

For $H_{h,s,t}$, balancedness is equivalent to $t-1\le s\le h+t$.
In the range $s,t\ge2$, \cref{cor:height-two} gives the bound throughout this balanced range. Jiang, Jiang and Ma require the additional hypothesis $h\ge s^3-1$ when $s-t\ge2$. Conlon and Janzer give the bound when $h\ge\max\{1,s-t+1\}$ and allow $t=1$ as well; the latter case is outside our hypotheses. The remaining balanced boundary $h=s-t\ge1$ has density $\rho=s$. For $h=1$, exchanging the two centres puts this boundary example within their theorem. For example, $(h,s,t)=(2,4,2)$ is balanced with
$\rho=4$, so \cref{cor:height-two} gives $\ex\bigl(n,(H_{2,4,2})_R^k\bigr)=O_k(n^{7/4})$ for every fixed $k\ge1$. This example satisfies neither the additional hypothesis of \cite[Theorem~1.2]{JJM22} nor that of \cite[Theorem~3.1]{CJ22}.

These comparisons concern trees whose non-root vertices induce a star. The following example illustrates \cref{thm:main} with a non-star internal tree and unequal numbers of root neighbours.

\begin{example}\label{ex:nonconstant-roots}
Let $T$ be obtained from the path $v_1v_2v_3v_4$ by attaching two root leaves to each vertex and one additional root leaf to $v_2$, and let $R$ be the set of attached leaves. Then $m=4$, $|R|=9$ and $\rho=3$. For non-empty $S\subseteq I$, let $c(S)$ be the number of components of $T[S]$. We have $e_S=3|S|-c(S)+\ind_{\{v_2\in S\}}\le3|S|$. Thus $(T,R)$ is balanced, and its root-neighbour counts along the path are $(2,3,2,2)$. By \cref{thm:main}, $\ex(n,T_R^k)=O_k(n^{5/3})$ for every fixed $k\ge1$, with matching order for every sufficiently large fixed $k$ by \cref{cor:order}.
\end{example}
\section{Reduction to leaf-rooted trees}\label{sec:general-roots}

The main theorem concerns trees whose root set is exactly the leaf set. The reduction below replaces a tree with an arbitrary independent root set by finitely many trees rooted at their leaves that have the same density and the same number of copies. The construction need not preserve the condition $d_R(v)\ge2$, so this is an independent reduction for \cref{conj:bc}.

\begin{lemma}\label{lem:decomposition}
Let $(T,R)$ be a balanced rooted tree with $R$ independent and $\rho>1$, and let $I_1,\dots,I_s$ be the connected components of $T[I]$. For each $i$, let $T_i$ consist of $I_i$, its root neighbours $R_i=N_T(I_i)\cap R$, and all edges of $T$ between these
vertices. Then $(T_i,R_i)$ is a balanced rooted tree of density $\rho$ whose root set is exactly its leaf set.
\end{lemma}
\begin{proof}
A root has at most one neighbour in $I_i$, since two such neighbours would be joined by a path in $T[I_i]$ and that path together with the root would be a cycle. Every neighbour in $R$ of a vertex of $I_i$ lies in $R_i$, so each vertex of $I_i$ has the same degree in $T_i$ as in $T$. By the case $X=\{v\}$ of \eqref{eq:balance}, this degree is at least $\rho>1$, so no vertex of $I_i$ is a leaf of $T_i$, while each vertex of $R_i$ has degree
one in $T_i$. Each vertex of $R_i$ has its unique neighbour in $I_i$ and $I_i$ is connected, so $T_i$ is connected; being a subgraph of the tree $T$, it is a tree, and $R_i$ is exactly its leaf set.

Since $T_i=T[R_i\cup I_i]$, we have $e(T_i)=e_{I_i}\le\rho|I_i|$ by
\cref{lem:balance}. The sets $E(T_i)$ partition $E(T)$: the root set is independent, and every edge of $T$ either joins two vertices of one $I_i$ or joins a vertex of $I_i$ to a root in $R_i$. Therefore
\begin{equation*}
	\sum_{i=1}^{s}e(T_i)\le\rho\sum_{i=1}^{s}|I_i|=\rho|I|=e(T)=\sum_{i=1}^{s}e(T_i),
\end{equation*}
so each inequality is an equality and $\rho(T_i,R_i)=\rho$.

Let $S\subseteq I_i$. A root adjacent to $S$ lies in $R_i$, and $T$ has no edge between
$S$ and $I_j$ for $j\ne i$, so $e(T[R\cup S])=e(T_i[R_i\cup S])$. Hence $e_S\le\rho|S|$ for
$(T,R)$ gives the same inequality inside $(T_i,R_i)$, and $(T_i,R_i)$ is balanced.

Contracting each $I_i$ and keeping the roots gives a tree: a cycle in the contraction
would lift to a cycle of $T$, because each $I_i$ is connected and each root has at most
one neighbour in $I_i$. Along this tree the graphs $(T_i)_{R_i}^k$ are joined at the common
root images, and the result is $T_R^k$.
\end{proof}

Let $H$ be a connected bipartite graph with a prescribed bipartition, and fix a
correspondence between the two classes of $H$ and the two labelled classes of a host. Let
$z(n,H)$ be the largest number of edges in a bipartite graph with labelled classes and at
most $n$ vertices that admits no embedding of $H$ preserving the prescribed classes.

\begin{lemma}\label{lem:one-vertex-gluing}
Let $H$ be obtained from connected bipartite graphs $H_1$ and $H_2$, with prescribed
bipartitions, by identifying one vertex of $H_1$ with one vertex of $H_2$ of the same
class. Then
\begin{equation}\label{eq:gluing}
 z(n,H)\le C_H\bigl(n+z(n,H_1)+z(n,H_2)\bigr),
\end{equation}
where $C_H$ depends only on $H$.
\end{lemma}

\begin{proof}
We deduce this from the gluing lemma of Dong, Gao and Liu~\cite[Lemma~2.1]{DGL25}.
If either $H_i$ is a single vertex, the claim is immediate. If both $H_i$ are trees,
then $H$ is a tree, and the usual minimum-degree argument gives $z(n,H)=O_H(n)$,
with the prescribed class correspondence.

Otherwise, put $M=\max\{z(n,H_1),z(n,H_2)\}$. Since some $H_i$ contains a cycle,
the standard random-deletion lower bound gives $\ex(n,H_i)\ge c n^{1+\alpha}$
for some $c,\alpha>0$ depending only on $H_i$; see also the proof of
\cite[Theorem~1.5]{DGL25}. Taking a bipartite subgraph retaining at least half the
edges shows that $M\ge(c/2)n^{1+\alpha}$ for all sufficiently large $n$.

Let $G$ have labelled bipartition $(A,B)$ and at most $n$ vertices, with the
interface prescribed to lie in $A$. Add isolated vertices to make $v(G)=n$.
If $e(G)>48v(H_1)M$, then every induced subgraph $G[A',B']$ with
$e(G[A',B'])\ge e(G)/(48v(H_1))$ has more than $M$ edges and hence contains
class-preserving copies of both $H_1$ and $H_2$, with their interface vertices in $A'$.
The polynomial lower bound for $M$ verifies the density hypothesis of
\cite[Lemma~2.1]{DGL25} for all sufficiently large $n$, taking $\varepsilon=\alpha/2$
and its two parts to be $(B,A)$. That lemma gives a copy of $H$;
its proof places the identified vertex in the second part, namely $A$,
so connectedness of $H$ ensures the prescribed class correspondence.
Thus $z(n,H)\le48v(H_1)M$ for sufficiently large $n$. Increasing $C_H$ to cover
the remaining values of $n$ proves \eqref{eq:gluing}.
\end{proof}

\begin{proposition}\label{prop:reduction}
Let $(T,R)$ be a balanced rooted tree with $R$ independent and $\rho>1$. There are
finitely many balanced trees $(T_i^\ast,R_i^\ast)$, depending only on $(T,R)$, rooted at
their leaves and of density $\rho$, such that for every fixed $k\ge1$,
\begin{equation}\label{eq:leaf-reduction}
 \ex(n,T_R^k)\le C_{T,k}\Bigl(n+\max_i\ex\bigl(n,(T_i^\ast)_{R_i^\ast}^k\bigr)\Bigr).
\end{equation}
\end{proposition}

\begin{proof}
For each piece $(T_i,R_i)$ of \cref{lem:decomposition} take two disjoint copies and let
$v$ and $v'$ be the two copies of a fixed vertex of $I_i$. Put $\alpha=\rho-1>0$ and
choose a positive even integer $\ell$ with $\ell\alpha\in\mathbb Z$. Join the two copies
by the path $v,w_1,\dots,w_\ell,v'$, and attach $b_j$ new root leaves at $w_j$, where
\begin{equation}\label{eq:root-additions}
 b_j=\lfloor j\alpha\rfloor-\lfloor(j-1)\alpha\rfloor-\ind_{\{j=\ell\}}
 \qquad(1\le j\le\ell),
\end{equation}
keeping all old roots. Let $(T_i^\ast,R_i^\ast)$ be the resulting tree.

\emph{Step 1.} If $j<\ell$, then $b_j\ge0$ by \eqref{eq:root-additions}, and $b_\ell=\lceil\alpha\rceil-1\ge0$.
In fact,
\[
 \min_{1\le j\le\ell}b_j=\lceil\alpha\rceil-1=\lceil\rho\rceil-2.
\]
Indeed, if $\alpha$ is an integer, then $b_j=\alpha$ for $j<\ell$
and $b_\ell=\alpha-1$; otherwise $b_j\ge\lfloor\alpha\rfloor$
for $j<\ell$ and $b_\ell=\lfloor\alpha\rfloor$.
Thus all new non-root vertices have at least one root neighbour when
$\rho>2$, and at least two when $\rho>3$.
Moreover $\sum_{j=1}^{\ell}b_j=\lfloor\ell\alpha\rfloor-1=\ell\alpha-1$. The new tree has $\ell$ new non-root vertices and
\begin{equation*}
	2e(T_i)+(\ell+1)+\sum_{j=1}^{\ell}b_j=2\rho|I_i|+\ell(1+\alpha)=\rho\bigl(2|I_i|+\ell\bigr)
\end{equation*}
edges, so its density is $\rho$. Every old non-root vertex keeps all its neighbours and every $w_j$ has its two path neighbours, so no non-root vertex is a leaf; every old root has degree one and every new leaf is a root. Hence $R_i^\ast$ is exactly the leaf set of $T_i^\ast$.

\emph{Step 2.} For $1\le j\le\ell$, put $s_j=\rho-b_j$. Give the edge $vw_1$ entirely to $w_1$, the edge $w_\ell v'$ entirely to $w_\ell$, each new root edge entirely to its non-root endpoint, and for $1\le j<\ell$ give $w_jw_{j+1}$ the share $\{j\alpha\}$ at
$w_j$ and $1-\{j\alpha\}$ at $w_{j+1}$, where $\{x\}=x-\lfloor x\rfloor$. Since $\{j\alpha\}-\{(j-1)\alpha\}=\alpha-b_j$ for $j<\ell$ and $b_\ell=\alpha+\{(\ell-1)\alpha\}-1$, the share received at $w_j$ from the path is $s_j=1+\alpha-b_j$; with the $b_j$ root edges at $w_j$ this is $\rho$.

Let $S\subseteq V(T_i^\ast)\setminus R_i^\ast$, let $S_1,S_2$ be its intersections with the two old non-root sets, identified with subsets of $I_i$, and put $W=\{j:w_j\in S\}$. Each edge counted by $e_S$ either belongs to an old piece or is a new edge. A counted new root edge has its entire share at a selected new vertex. The same holds for a counted end edge of the connecting path; a counted internal path edge has both endpoints selected. Thus the shares at $\{w_j:j\in W\}$ cover every
counted new edge, and
\begin{equation*}
	e_S\le e_{S_1}(T_i)+e_{S_2}(T_i)+\sum_{j\in W}(s_j+b_j)
	\le\rho|S_1|+\rho|S_2|+\rho|W|=\rho|S|.
\end{equation*}
Thus $(T_i^\ast,R_i^\ast)$ is balanced by \cref{lem:balance}.

\emph{Step 3.} The path has $\ell+1$ edges, an odd number, so $v$ and $v'$ lie in opposite classes in every 2-colouring of $T_i^\ast$. Let $c$ be a class correspondence for $(T_i)_{R_i}^k$ and let $G$ be a bipartite graph with labelled classes that admits no embedding of $(T_i)_{R_i}^k$ with the correspondence $c$. An embedding of $(T_i^\ast)_{R_i^\ast}^k$ in $G$ contains two copies of $(T_i)_{R_i}^k$, one from each copy of $T_i$ in $T_i^\ast$. Both are copies of the required rooted blow-up, since all old roots remain roots; and the two copies are embedded with opposite correspondences, since $v$ and $v'$ correspond to each other and lie in opposite classes. One of them is therefore embedded with the correspondence $c$, which is impossible. Hence $G$ admits no embedding of $(T_i^\ast)_{R_i^\ast}^k$, and therefore $e(G)\le\ex\bigl(n,(T_i^\ast)_{R_i^\ast}^k\bigr)$. Taking the maximum over such $G$ gives
\begin{equation*}
	z\bigl(n,(T_i)_{R_i}^k\bigr)\le\ex\bigl(n,(T_i^\ast)_{R_i^\ast}^k\bigr).
\end{equation*}

\emph{Step 4.} Apply \cref{lem:one-vertex-gluing} along the tree of
\cref{lem:decomposition}. Root that tree at a piece and process the pieces in order of increasing distance from it. When a piece is processed, its parent root is already present and its remaining roots are new, so the piece is attached at one vertex; the classes agree because both graphs inherit the bipartition of $T$. Each application of \eqref{eq:gluing} multiplies the constant and adds a linear term, hence
\begin{equation*}
	z(n,T_R^k)\le C_{T,k}\Bigl(n+\sum_iz\bigl(n,(T_i)_{R_i}^k\bigr)\Bigr).
\end{equation*}
Now, let $G$ be a graph on at most $n$ vertices with no embedding of $T_R^k$, and let $G'\subseteq G$ be a bipartite subgraph with at least $e(G)/2$ edges. Then $G'$ has no embedding of $T_R^k$, so $e(G')\le z(n,T_R^k)$; with the previous display and Step 3,
\begin{equation*}
	e(G)\le2z(n,T_R^k)
	\le C_{T,k}\Bigl(n+\max_i\ex\bigl(n,(T_i^\ast)_{R_i^\ast}^k\bigr)\Bigr),
\end{equation*}
which is \eqref{eq:leaf-reduction}.

If $\rho=1$, then $e(T)=|I|$; since $T$ is a tree and $R$ is independent, $|R|=1$, so
$T_R^k$ is a tree and $\ex(n,T_R^k)=O_{T,k}(n)$. The statement is therefore restricted to
$\rho>1$.
\end{proof}

\begin{remark}\label{rem:independent-roots}
The upper bound of \cref{thm:main} also holds for balanced rooted trees with an arbitrary independent root set, provided $d_R(v)\ge2$ for every $v\in I$. Indeed, every piece $(T_i,R_i)$ of \cref{lem:decomposition} inherits this property, because all root neighbours of a vertex of $I_i$ lie in $R_i$. By \cref{prop:embedding} and \cref{lem:regularisation},
$z(n,(T_i)_{R_i}^k)=O_{T,k}(n^{2-1/\rho})$ for either correspondence of the prescribed bipartition. Applying \cref{lem:one-vertex-gluing} along the tree of
\cref{lem:decomposition}, then gives $\ex(n,T_R^k)=O_{T,k}(n^{2-1/\rho})$ for the general independent root set.
\end{remark}
\section{Concluding remarks}\label{sec:remarks}

\subsection{The number of copies}\label{sec:copies}

Let $T[k]$ be the ordinary blow-up in which each vertex of $T$ is replaced by an independent set of $k$ vertices and each edge by a complete bipartite graph. There is a copy of $T_R^k$ in $T[k]$: map each shared root to one clone of its template vertex,
and map the $k$ copies of each non-root vertex to its $k$ different clones. Thus, by \cite[Theorem~1.6]{GJN22},
\begin{equation*}
	\ex(n,T_R^k)\le\ex(n,T[k])=O_{T,k}(n^{2-1/k}).
\end{equation*}
For $k<\rho$, this exponent is smaller than $2-1/\rho$; for $k=\rho$, the two exponents agree. The main theorem gives the upper bound $O_{T,k}(n^{2-1/\rho})$
for every fixed copy number $k$. The matching lower bound requires
$k$ sufficiently large, as stated in \cref{cor:order}. At $k=1$, the forbidden graph is a tree and its Tur\'an number is only $O_T(n)$.

\subsection{Fewer root neighbours}\label{sec:open}

The two-root condition is needed at the resampling stage, where $y$ supplies two distinct roots. The terminal packing step uses a different requirement: the conditional acceptance weight is bounded below by a fixed positive constant, while no non-root vertex retains a non-negligible conditional probability of mapping to any fixed host vertex.

\begin{question}
Let $(T,R)$ be a balanced tree rooted at its leaves. Suppose every non-root vertex has at least one root neighbour and some have exactly one. Does $\ex(n,T_R^k)=O_{T,k}(n^{2-1/\rho})$ hold for every fixed $k\ge1$?
\end{question}

Some such trees are covered by earlier results, including
\cite[Theorem~3.1]{CJ22}, but the question for arbitrary internal trees remains. The general reduction in \cref{prop:reduction}, by contrast, preserves density and balancedness but need not preserve a prescribed lower bound on root-neighbour counts. In particular, when $1<\rho\le2$, the connecting path contains a vertex with no root neighbour. Thus this reduction alone  does not remove the root-neighbour hypothesis.

\section*{Declaration of competing interest}
The authors declare no competing interests.

\section*{Acknowledgements}
The authors thank the developers of Lean and Mathlib for maintaining the proof assistant and library used in this work. Chang Liu is supported by the National Natural Science Foundation of China (Grant No. 12601695).

\section*{Declaration of AI usage}
This work was carried out with the assistance of DeepSeek-V4.1-Flash 1214. The AI system was used in discussions of the mathematical argument and for parts of the mathematical reasoning, for language editing and polishing of the manuscript, and for the Lean~4 formalization of \cref{thm:main}.

\section*{Lean formalization}
The upper bound in \cref{thm:main} has a Lean~4 formalization using Lean~4.36.0 and Mathlib4 at commit \texttt{fc4f59e}. The formalization proves \cref{prop:embedding} and carries out the conditional-distribution and phase arguments of Sections~\ref{sec:conditional} and~\ref{sec:proof} in the leaf-rooted setting; auxiliary statements are formalized in the forms required by this proof. The formalization uses as a single explicit axiom \texttt{LeafCondition.exact\_regularisation} the exact regularisation lemma-\cref{lem:regularisation} (a consequence of \cite[Theorem~1.15]{CJMM26}): from a dense graph it produces a bipartite $d$-regular subgraph. The formalized final deduction then applies \cref{prop:embedding} with $\kappa=1$. The axiom audit shows that \cref{thm:main} depends only on this axiom and the standard Lean axioms \texttt{propext}, \texttt{Classical.choice} and \texttt{Quot.sound}, and the development contains no \texttt{sorry}; in particular, the final deduction is verified conditional on \cref{lem:regularisation}. The audit does not verify \cite[Theorem~1.15]{CJMM26} itself. The corollaries, the applications, the reduction to general independent root sets, and the remarks are not included. The source files and the axiom audit script \texttt{AuditAxioms.lean} are available at \url{https://github.com/clnudt/A_Leaf_Condition_for_Bukh_Conlon_Conjecture}.

The authors have checked the argument and the final text and take full responsibility for the mathematical content.

%

\end{document}